\documentclass[a4paper, 11pt]{amsart}
\pdfoutput=1 

\usepackage{tikz}
\usetikzlibrary{positioning,calc}

\usepackage{microtype}
\DeclareMicrotypeSet*[expansion]{basictext}{encoding={*},family={rm*}}
\usepackage[margin=2.5cm]{geometry}

\usepackage[style=numeric, citestyle=numeric-comp, backend=biber, sorting=nyt, maxbibnames=99, urldate=long]{biblatex}
\renewbibmacro*{url+urldate}{%
  \usebibmacro{url}%
  \iffieldundef{urlyear}
    {}
    {\setunit{\addspace}%
     \usebibmacro{urldate}}}

\usepackage{enumitem}
\usepackage{ifthen}

\usepackage{caption}
\usepackage{wrapfig}

\usepackage{bm}
\usepackage{centernot}
\usepackage{dsfont}
\renewcommand{\mathbb}[1]{\mathds{#1}}

\newcommand{\NN}{\mathbb N}
\newcommand{\ZZ}{\mathbb Z}
\newcommand{\QQ}{\mathbb Q}

\NewDocumentCommand{\FF}{e{_}}{\mathbb F\IfValueT{#1}{_{\mkern-3mu#1}}}

\newcommand{\tinv}{\mathsf{t}}
\newcommand{\mm}{\mathfrak{m}}
\newcommand{\nn}{\mathfrak{n}}

\DeclareMathOperator{\ord}{ord}

\DeclareMathOperator{\Sym}{Sym}
\DeclareMathOperator{\Wr}{Wr}
\DeclareMathOperator{\diag}{diag}

\usepackage{mathtools}
\newcommand{\defas}{\coloneqq}
\newcommand{\asdef}{\eqqcolon}

\usepackage{amsmath, amssymb, amsthm}

\usepackage{url}
\usepackage[dvipsnames]{xcolor}

\definecolor{darkred}{RGB}{160,0,0}
\definecolor{darkpurple}{RGB}{120,0,120}
\definecolor{lightpurple}{RGB}{140,50,150}
\definecolor{darkblue}{RGB}{0,0,160}

\usepackage{hyperref}
\hypersetup{
  colorlinks,
  citecolor=lightpurple,
  filecolor=black,
  linkcolor=darkblue,
  urlcolor=darkblue
}
\theoremstyle{definition}
\newtheorem{theorem}{Theorem}[section]
\newtheorem{lemma}[theorem]{Lemma}
\newtheorem{proposition}[theorem]{Proposition}

\newtheorem{remark}[theorem]{Remark}
\newtheorem{corollary}[theorem]{Corollary}

\newcommand{\TodoColor}[2]{\colorlet{TodoColor#1}{#2}}
\TodoColor{Default}{darkred}
\TodoColor{Outline}{darkblue}
\TodoColor{Thoughts}{darkpurple}

\NewDocumentEnvironment{TodoList}{oO{TODO\IfNoValueF{#1}{~(#1)}}+b}{%
  \begingroup%
  \noindent\sffamily\color{TodoColor\IfNoValueTF{#1}{Default}{#1}}%
  \textbf{#2:}
  \ifthenelse{\isundefined{\notodo}}{%
    \begin{itemize}
    #3
    \end{itemize}%
  }{[...]}%
  \endgroup%
}{}

\usepackage{xspace}
\NewDocumentCommand{\todo}{oO{TODO\IfNoValueF{#1}{~(#1)}}+m}{%
  \begingroup%
  \noindent\sffamily\color{TodoColor\IfNoValueTF{#1}{Default}{#1}}%
  \textbf{#2:} #3%
  \endgroup%
  \xspace%
}

\DeclareMathOperator{\supp}{supp}

\DeclareMathOperator{\Exp}{Exp}

\title[Containment of polynomials with at most $k$ terms in ideals]{Containment of polynomials with at most $k$ terms in ideals is undecidable for every $k\geq 3$}

\author{Anna Hofer}
\address[Anna Hofer]{Otto-von-Guericke-Universität, Magdeburg, Germany}
\email{anna.hofer@ovgu.de}


\date{\today}

\begin{document}
\maketitle
\begin{abstract}
  We prove that for every fixed $k \geq 3$ no algorithm decides whether an
  ideal in a polynomial ring over $\QQ$ contains a nonzero polynomial with
  at most $k$ terms.  The proof is a reduction from Hilbert's tenth
  problem, which is undecidable by the MRDP theorem.  The reduction
  extends the known case of trinomials to four and five terms, and a
  product construction gives the result for more terms.  If Hilbert's
  tenth problem over $\QQ$ is undecidable, as announced in October 2026,
  a shorter reduction from this problem yields the result for
  zero-dimensional ideals generated in degree at most $k$.
\end{abstract}

\section{Introduction}\label{sec:introduction}
We consider the following decision problem for a fixed integer $k\geq 1$. 
\begin{center}
  \emph{Given finitely many generators of an ideal
  $I \subseteq \QQ[x_1, \dots, x_m]$, does $I$ contain a nonzero
  polynomial with at most $k$ terms?}
\end{center}
Every polynomial $f$ is in a unique way a sum of nonzero scalar
multiples of pairwise distinct monomials, the \emph{terms} of $f$.  The
exponent vectors of these monomials form the \emph{support}
$\supp(f) \subseteq \NN^m$, so $f$ has $|\supp(f)|$ terms. We call a
polynomial with exactly $k$ terms a \emph{$k$-nomial}. For an ideal $I \subseteq \QQ[x_1, \dots, x_m]$ let $\tinv(I)$ be the least number of terms of a nonzero element of $I$, so
\[
  \tinv(I) \defas \min\bigl\{\,|\supp(f)| : f \in I,\ f \neq 0\,\bigr\},
\]
where we set $\tinv(0) \defas \infty$. Thus the problem asks whether $\tinv(I) \leq k$.

The problem is \emph{decidable} if there is an algorithm which, for
every input, stops after finitely many steps with the answer YES if
$\tinv(I) \leq k$ and NO otherwise, and it is \emph{undecidable} if no such
algorithm exists.  Our model of computation is the Turing machine.

For $k = 1$ the problem is decidable, since the ideal $I$ contains a monomial if and
only if the saturation $I : (x_1 \cdots x_m)^\infty$ is the unit
ideal~\cite{Miller2016monomials}, and Gr\"obner bases compute
saturations. For $k = 2$ no such direct test is known, but the problem is
nevertheless decidable.  Jensen, Kahle, and Katth\"an give an algorithm
which decides whether $I$ contains a
binomial~\cite[Theorem~1]{JensenKahleKatthan2017}.  Kreuzer and Walsh
compute the whole \emph{binomial part} of $I$, the ideal generated by the
binomials in $I$~\cite{KreuzerWalsh2023}. Derksen and Masser, who met the question in the study of mixing for
algebraic $\ZZ^d$-actions, write of ``the problem of finding the
`shortest' polynomial in a given ideal'' that ``in zero characteristic
this problem is surprisingly difficult and probably there is in general
no effective algorithm''~\cite[p.~2628]{DM3}.  For $k = 3$ this is
confirmed in~\cite{BoegeHoferKahle2026}.  Our main result is that
$k = 1$ and $k = 2$ are the only decidable cases.

\begin{theorem}\label{thm:fixed_k}
  Let $k \geq 3$ be an integer.  There is
  no algorithm that, given finitely many generators of an ideal
  $I \subseteq \QQ[x_1, \dots, x_m]$, decides whether
  $\tinv(I) \leq k$.
\end{theorem}

Undecidability is usually proved by reduction from a problem already
known to be undecidable.  A decision problem $A$ is \emph{many-one
reducible} to a decision problem $B$ if there is an algorithm which
transforms every instance of $A$ into an instance of $B$ with the same
answer.  An algorithm for $B$ would then decide $A$ as well.  Hence, if $A$
is undecidable, so is $B$.  Two decision problems are \emph{many-one
equivalent} if each is many-one reducible to the other.  We prove
Theorem~\ref{thm:fixed_k} by a
many-one reduction from Hilbert's tenth problem, which asks whether a
polynomial $P \in \ZZ[y_1, \dots, y_n]$ has an integral zero.  Davis, Putnam, Robinson, and Matiyasevich showed, in work spanning the
two decades from 1950 to 1970~\cite{Davis1953, Robinson1952,
DavisPutnamRobinson1961, Matiyasevich1970}, that every computably
enumerable set $S \subseteq \NN$ is \emph{Diophantine}: there is a
polynomial $U \in \ZZ[a, y_1, \dots, y_r]$ such that for all
$a \in \NN$
\[
  a \in S \iff U(a, y) = 0 \text{ for some } y \in \NN^r .
\]
By Lagrange's four-square theorem, replacing each $y_i$ by a sum of
four squares of new variables gives a polynomial
with the same property for zeros in $\ZZ^{4r}$.  The
set of encodings of Turing machines that halt on the empty input is
computably enumerable, so the halting problem is many-one reducible
to Hilbert's tenth problem.

As in~\cite{BoegeHoferKahle2026}, our reduction computes from
$P \in \ZZ[y_1, \dots, y_n]$ generators of an ideal $I_P$ with
$\tinv(I_P) \leq k$ if and only if $P$ has an integral zero.  Composed
with the reduction above, it makes the halting problem many-one
reducible to our problem, which proves Theorem~\ref{thm:fixed_k}.  For
$k = 3$ such an ideal is constructed
in~\cite[Theorem~4.5]{BoegeHoferKahle2026}, with $\tinv(I_P) = 3$ if
$P$ has an integral zero and $\tinv(I_P) = 4$ otherwise.  Our second
main result gives the same statement for four and five terms.

\begin{theorem}\label{thm:main}
  Let $k \in \{4, 5\}$.  There is an algorithm which computes from a
  polynomial $P \in \ZZ[y_1, \dots, y_n]$ generators of a zero-dimensional
  ideal $I_P$ in a polynomial ring over $\QQ$ such that
  \[
    \tinv(I_P) =
    \begin{cases}
      k, & \text{if } P \text{ has a zero in } \ZZ^n, \\
      k + 1, & \text{otherwise}.
    \end{cases}
  \]
  The ideal $I_P$ lies in $\QQ[X_1, \dots, X_{k-1}, D_1, \dots, D_N]$
  for an integer $N \geq 1$ computed from $P$, and its generators have
  total degree at most $17$ if $k=4$ and $36$ if $k =5$.
\end{theorem}

Theorem~\ref{thm:fixed_k} follows from Theorem~\ref{thm:main} and the
case $k = 3$ by the elementary product construction of
Section~\ref{sec:fixed_k}: for an integer $m \geq 1$, multiplying $I_P$
by the ideal $((y - 1)^{m-1})$ in a new variable $y$ multiplies $\tinv$
by $m$.

Hilbert's tenth problem over $\QQ$ asks whether a polynomial
$P \in \ZZ[y_1, \dots, y_n]$ has a zero in~$\QQ^n$.  Its
undecidability was announced in 2026~\cite{OpenAI2026}, and Bhargava
and Burungale, inspired by that approach, announced that $\ZZ$ is
Diophantine in~$\QQ$, which also gives
undecidability~\cite{BhargavaBurungale2026}.  Neither work is refereed
or formalized at the time of writing.  In Section~\ref{sec:h10q} we
reduce Hilbert's tenth problem over $\QQ$ to our problem.  For every
$k \geq 3$, the algorithm of Theorem~\ref{thm:h10q} computes from $P$
an ideal $I_P'$ with $\tinv(I_P') = k$ if $P$ has a zero in $\QQ^n$ and
$\tinv(I_P') = k + 1$ otherwise.  The ideals $I_P'$ are zero-dimensional and
generated in total degree at most $k$.

\subsection*{Related work}
A more detailed account of the literature is given
in~\cite{BoegeHoferKahle2026}, the direct predecessor of this paper.

The question whether $I$ contains a $k$-nomial leads to unit equations.  A
$k$-nomial in the extension $IL$ of $I$ to the Laurent polynomial ring
$L = \QQ[x_1^{\pm 1}, \dots, x_m^{\pm 1}]$ is a relation
\begin{equation}\label{eq:unit_equation}
  a_1u_1 + \dots + a_ku_k = 0
\end{equation}
in the algebra $L/IL$ with nonzero coefficients $a_i \in \QQ$ and unknowns $u_i$
in the image of the group of Laurent monomials, which is a finitely generated
group.  We call~\eqref{eq:unit_equation} a \emph{unit equation} if the
$a_i$ are fixed.  Unit equations originate in algebraic number theory,
where the unknowns are $S$-units of a number field.  A solution of~\eqref{eq:unit_equation} is
\emph{nondegenerate} if no nonempty proper subsum vanishes.  If $IL$ is prime, then $L/IL$ embeds into a field of
characteristic zero, and the unit equation~\eqref{eq:unit_equation} has, up to a common factor, only finitely many nondegenerate solutions.  Their number is bounded in terms of $k$ and $m$ alone~\cite[Theorem~6.1.3]{EvertseGyory}.  For $k \geq 4$ this finiteness
is not effective: the proofs give no method to determine the
solutions~\cite[p.~128]{EvertseGyory}.  However, in positive
characteristic, the solutions admit an effective description for prime
ideals~\cite{DM1}, and by a result of Dong and
Shafrir~\cite{DongShafrir} the question whether $\tinv(I) \leq k$ is
decidable over finite fields for every
$k$~\cite[Proposition~6.2]{BoegeHoferKahle2026}.

In one variable every ideal is principal, and a short element of $(f)$
is a sparse multiple of~$f$.  For squarefree $f$ over a number field it
is decidable whether $(f)$ contains a
trinomial~\cite[Proposition~6.1]{BoegeHoferKahle2026}.  The proof rests
on a degree bound of Bilu and Luca for trinomials vanishing on given
algebraic numbers~\cite[Theorem~1.2]{BiluLuca2020}.  For every fixed
$k$, Giesbrecht, Roche, and Tilak compute a multiple of $f \in \QQ[x]$
with at most $k$ terms whose height is at most a given bound, if one
exists, provided $f$ has no repeated cyclotomic
factors~\cite[Theorem~4.6]{GiesbrechtRocheTilak2012}.  For $k \geq 4$ it
is open whether $\tinv((f)) \leq k$ is decidable in one variable.

Sparsity is a complexity measure besides the degree.  Plaisted used the
number of terms for early hardness
results~\cite{Plaisted1977, Plaisted1984}.  Computing the degree of
the least common multiple of sparse univariate integer polynomials is
NP-hard, and so is deciding whether finitely many such polynomials
have a common factor~\cite[Theorem~3.3]{Plaisted1984}.
Fewnomial theory bounds the number of nondegenerate positive real
solutions of a polynomial system in terms of the number of its
monomials, independently of the degrees~\cite{Khovanskii1980,
BihanSottile2007}.

\subsection*{Outline}
Section~\ref{sec:fixed_k} proves Theorem~\ref{thm:fixed_k} from
Theorem~\ref{thm:main} and~\cite[Theorem~4.5]{BoegeHoferKahle2026}.
The proof of Theorem~\ref{thm:main} takes up
Sections~\ref{sec:setting} to~\ref{sec:main} and follows the method
of~\cite{BoegeHoferKahle2026}.  Section~\ref{sec:setting} outlines the reduction from Hilbert's tenth
problem to our problem, with a diagram in Figure~\ref{fig:reduction},
and defines the $k$-nomials whose exponents encode an integer vector.
The reduction has three ingredients.  Section~\ref{sec:base} constructs
a base ideal whose elements with at most $k$ terms are known,
Section~\ref{sec:target} a target algebra whose kernel selects among
them, and Section~\ref{sec:main} compilers which translate $P$ into the
forms the target algebra needs.
Some consequences are collected in Section~\ref{sec:consequences}.
Finally, Section~\ref{sec:h10q} shows that the target algebra alone
gives a reduction from Hilbert's tenth problem over $\QQ$ for every
$k \geq 3$, and Corollary~\ref{cor:h10q} states the conditional
undecidability that follows.

\subsection*{AI disclosure}
Coding agents and large language models contributed to this paper.  The
author used Claude Code (Anthropic) with several models, among them
Claude Fable 5.1, to find and write proofs, to proofread
the manuscript, and to search the literature.  The construction for
$k \in \{4, 5\}$ and its proofs were developed in dialogue with the
coding agent over many iterations.  The author has examined, revised, and
rewritten the manuscript extensively and takes responsibility for the
correctness of the results.  The results of this paper are fully
formalized in Lean~4 with Mathlib, and the formalization is available at
\url{https://github.com/annahofer00/k-terms-undecidable-lean.git}.  The author has checked that the formal
statements match the statements in this paper.

\section{Undecidability for $k\geq 3$}\label{sec:fixed_k}
This section proves Theorem~\ref{thm:fixed_k} from Theorem~\ref{thm:main}
and the trinomial case of~\cite[Theorem~4.5]{BoegeHoferKahle2026}. The first ingredient is the behavior of $\tinv$ under products. Let $I$ and $J$ be nonzero ideals in a polynomial ring $K[\bar x]$ over a field $K$. Then $\tinv(I\cdot J) \leq \tinv(I)\, \tinv(J)$: for $f_0 \in I$
and $g_0 \in J$ with $\tinv(I)$ and $\tinv(J)$ terms, the product $f_0g_0 \in I \cdot J$ is nonzero and has at most $\tinv(I) \, \tinv(J)$ terms. The inequality can be strict, since terms may cancel: for $I = (x-1)$ and $J = (x+1)$ in $\QQ[x]$ the product is $(x^2 - 1)$, so $\tinv(I \cdot J) = 2 < 4 = \tinv(I) \, \tinv(J)$. In disjoint polynomial rings equality holds. 

\begin{lemma}\label{lem:disjoint_mult}
  Let $K$ be a field and let $I \subseteq K[\bar x]$ and
  $J \subseteq K[\bar y]$ be nonzero ideals in disjoint sets of
  variables.  Then the product of the extensions of $I$ and $J$ to
  $K[\bar x, \bar y]$ satisfies
  \[
    \tinv(I \cdot J) = \tinv(I) \, \tinv(J).
  \]
\end{lemma}
\begin{proof}
    For the lower bound let $h \in I \cdot J$ be nonzero.  The ideal
  $I \cdot J$ is generated by the products $fg$ with $f \in I$ and
  $g \in J$.  Hence $h = \sum_{l=1}^r f_lg_l$ with
  $f_l \in I$ and $g_l \in J$.  Write $f_l = \sum_a c_{l,a}x^a$ and
  $g_l = \sum_b d_{l,b}y^b$ with $c_{l,a}, d_{l,b} \in K$, and put
  \[
    h_a \defas \sum_{l=1}^r c_{l,a}g_l \in J, \qquad
    p_b \defas \sum_{l=1}^r d_{l,b}f_l \in I.
  \]
  Then $h = \sum_a x^ah_a = \sum_b p_by^b$, and the coefficient of
  $x^ay^b$ in $h$ equals the coefficient of $y^b$ in $h_a$ and the
  coefficient of $x^a$ in $p_b$.  Fix $b$ with $p_b \neq 0$, which
  exists since $h \neq 0$.  Then $p_b$
  has at least $\tinv(I)$ terms, and for every monomial $x^a$ of $p_b$
  the monomial $x^ay^b$ lies in the support of $h$, so $h_a \neq 0$.
  Hence at least $\tinv(I)$ of the $h_a$ are nonzero, each of them has
  at least $\tinv(J)$ terms, and
  \[
    |\supp(h)| = \sum_a |\supp(h_a)| \geq \tinv(I)\,\tinv(J). \qedhere
  \]
\end{proof}

We need two more short lemmas before we can prove Theorem~\ref{thm:fixed_k}. The following lemma is due to Haj\'os~\cite{Hajos1953}.  We include a short proof.

\begin{lemma}[Haj\'os]\label{lem:hajos}
  Let $K$ be a field of characteristic zero, let $f \in K[x]$ be a
  nonzero polynomial with $r$ terms, and let $\gamma \in K \setminus \{0\}$.
  Then the multiplicity of $\gamma$ as a root of $f$ is at most $r - 1$.
\end{lemma}
\begin{proof}
  Write $f = \sum_{j=1}^r c_jx^{a_j}$ with pairwise distinct
  $a_j \in \NN$ and $c_j \in K \setminus \{0\}$, and let
  $\theta \defas x\,\frac{d}{dx}$ on $K[x]$.  Then $\theta x^a = ax^a$,
  so $\theta^if = \sum_{j=1}^rc_ja_j^i\,x^{a_j}$ for $i \geq 0$.
  Suppose that $(x - \gamma)^r$ divides $f$.  If $(x - \gamma)^s$ divides
  a polynomial $g$ with $s \geq 1$, then $(x - \gamma)^{s-1}$ divides
  $g'$ and hence $\theta g$.  So $(x - \gamma)^{r-i}$ divides $\theta^if$,
  and $(\theta^if)(\gamma) = 0$ for $0 \leq i \leq r - 1$, that is,
  \[
    \sum_{j=1}^r a_j^i\,c_j\gamma^{a_j} = 0 \qquad (0 \leq i \leq r - 1).
  \]
  The matrix $(a_j^i)_{0 \leq i \leq r-1,\,1 \leq j \leq r}$ is a
  Vandermonde matrix.  Its determinant
  $\prod_{1 \leq j < l \leq r}(a_l - a_j)$ is nonzero, since the $a_j$
  are pairwise distinct integers and $K$ has characteristic zero.  Hence
  $c_j\gamma^{a_j} = 0$ for all $j$.  Since $\gamma \neq 0$, all $c_j$
  vanish, a contradiction.
\end{proof}
For an integer $m \geq 1$ and a variable $y$ put
\[
  J_m \defas \bigl((y-1)^{m-1}\bigr) \subseteq \QQ[y] .
\]
\begin{lemma}\label{lem:Jm}
  For every integer $m \geq 1$ we have $\tinv(J_m) = m$.
\end{lemma}
\begin{proof}
  The generator $(y-1)^{m-1}$ has exactly $m$ terms, since
  the binomial coefficients are nonzero in characteristic zero. Let $f$ be a nonzero element of $J_m$. It vanishes at $1$ to order at least
  $m - 1$, so by Lemma~\ref{lem:hajos} it has at least $m$ terms.
\end{proof}
With the three lemmas in place, Theorem~\ref{thm:fixed_k} follows.
\begin{proof}[Proof of Theorem~\ref{thm:fixed_k}]
  For $k_0 \in \{3, 4, 5\}$ there is an algorithm which computes from
  $P \in \ZZ[y_1, \dots, y_n]$ generators of an ideal $I_P$ in a
  polynomial ring over $\QQ$ in finitely many variables with $\tinv(I_P) = k_0$ if $P$ has an
  integral zero and $\tinv(I_P) = k_0 + 1$ otherwise: for $k_0 = 3$ this
  is~\cite[Theorem~4.5]{BoegeHoferKahle2026}, and for $k_0 \in \{4, 5\}$
  it is Theorem~\ref{thm:main}.

  Let $k \geq 3$.  We choose $k_0 \in \{3, 4, 5\}$ and $m \geq 1$ with
  \[
    k_0m \leq k \leq (k_0 + 1)m - 1 .
  \]
  For $k \in \{3, 4, 5\}$ take $k_0 = k$ and $m = 1$, and for $k = 8$
  take $k_0 = 4$ and $m = 2$.  For every other $k \geq 6$ take $k_0 = 3$
  and $m = \lfloor k/3 \rfloor$: then $k - 3m \leq 2 \leq m - 1$ if
  $m \geq 3$, and $k - 3m \leq 1 = m - 1$ if $m = 2$, that is, for
  $k \in \{6, 7\}$.

  Let $y$ be a new variable.  By Lemma~\ref{lem:Jm},
  $\tinv(J_m) = m$.  Generators of the
  product $I_P \cdot J_m$ in the polynomial ring of $I_P$ with $y$
  adjoined are the products of the generators of $I_P$ with
  $(y - 1)^{m-1}$, hence computable from $P$. By Lemma~\ref{lem:disjoint_mult},
  \[
    \tinv(I_P \cdot J_m) = m\,\tinv(I_P) \in \{k_0m, (k_0 + 1)m\} .
  \]
  Since $k_0m \leq k < (k_0 + 1)m$, we have $\tinv(I_P \cdot J_m) \leq k$
  if and only if $\tinv(I_P) = k_0$, that is, if and only if $P$ has an
  integral zero.  An algorithm deciding $\tinv(I) \leq k$ would
  therefore decide the existence of integral zeros of integer
  polynomials, which is impossible by the MRDP theorem~\cite{DavisPutnamRobinson1961,
  Matiyasevich1970}.
\end{proof}

\section{Recorders}\label{sec:setting}
The exponents of a Laurent polynomial can store an integer vector.  The
reduction builds, for every $d \in \ZZ^N$, a Laurent polynomial
$\sigma_d$ with $k$ terms whose exponents store $d$, and from $P$ an
ideal which contains $\sigma_d$ exactly when $d$ solves a system of
equations that has an integral solution if and only if $P$ does.

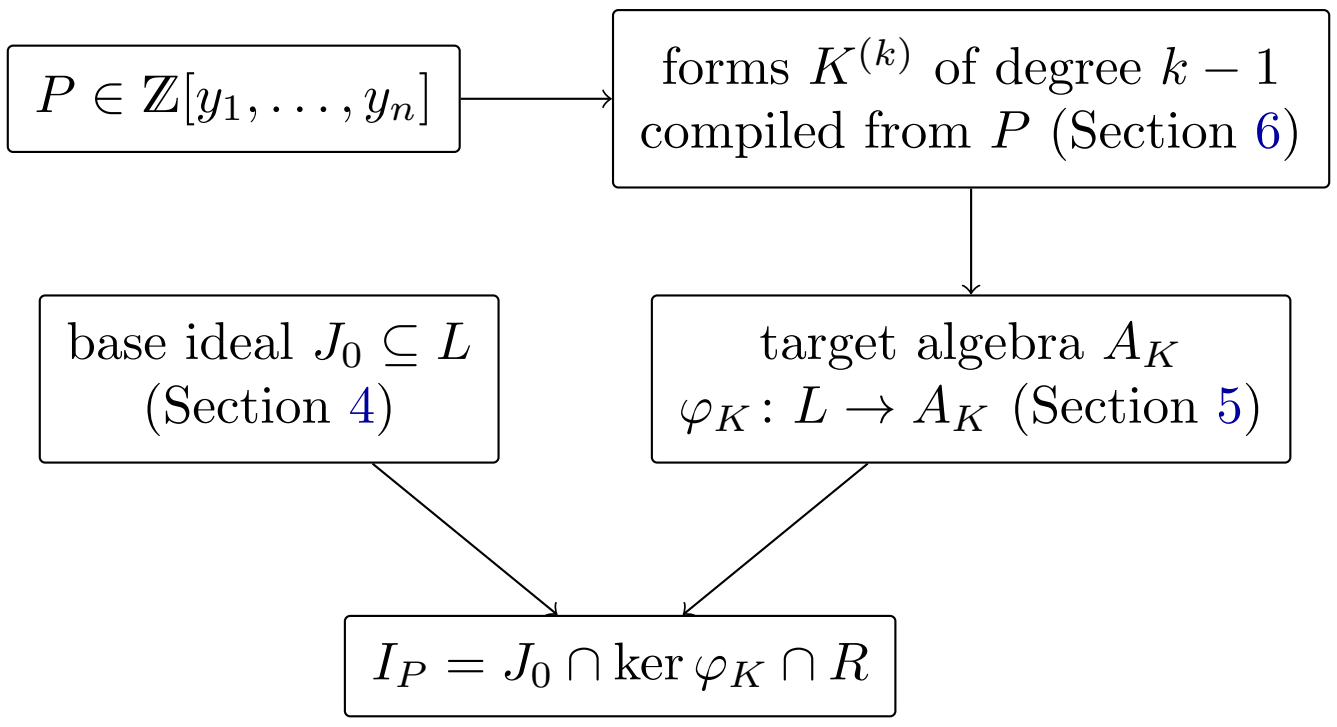
\begin{figure}[ht]
\centering
\begin{tikzpicture}[node distance=7mm and 10mm,
  box/.style={draw, rounded corners=1pt, align=center, font=\small, inner sep=5pt}]
  \node[box] (P) {$P \in \ZZ[y_1, \dots, y_n]$};
  \node[box, right=of P] (K) {forms $K^{(k)}$ of degree $k - 1$\\
    compiled from $P$ (Section~\ref{sec:main})};
  \node[box, below=of K] (A) {target algebra $A_K$\\
    $\varphi_K\colon L \to A_K$ (Section~\ref{sec:target})};
  \node[box, left=of A] (J) {base ideal $J_0 \subseteq L$\\ (Section~\ref{sec:base})};
  \node[box, below=of $(J.south)!0.5!(A.south)$, anchor=north, yshift=-3mm]
    (I) {$I_P = J_0 \cap \ker\varphi_K \cap R$};
  \draw[->] (P) -- (K);
  \draw[->] (K) -- (A);
  \draw[->] (A) -- (I);
  \draw[->] (J) -- (I);
\end{tikzpicture}
\caption{The reduction from $P$ to $I_P$.}
\label{fig:reduction}
\end{figure}
\subsection*{Outline of the reduction}
As in~\cite{BoegeHoferKahle2026}, the proof of Theorem~\ref{thm:main}
has three steps, carried out in Sections~\ref{sec:base},
\ref{sec:target}, and~\ref{sec:main} and shown in
Figure~\ref{fig:reduction}.
\begin{itemize}
  \item \emph{Base ideal.}  An ideal $J_0$ of
    the Laurent polynomial ring, independent of $P$, whose elements with
    at most $k$ terms are known by Theorem~\ref{thm:base}: up to units,
    the recorders and certain Laurent polynomials in $D_1, \dots, D_N$
    alone.
  \item \emph{Target algebra.}  For forms
    $K_1, \dots, K_M$ of degree $k - 1$ in the variables
    $d_1, \dots, d_N, z$, a finite-dimensional algebra $A_K$ and a
    homomorphism $\varphi_K$ into it.  By Corollary~\ref{cor:target},
    for $d \in \ZZ^N$ the recorder $\sigma_d$ lies in $\ker\varphi_K$
    exactly when the forms vanish at the point $(d, 1)$, and the other
    short elements of $J_0$ lie in $\ker\varphi_K$ only if the forms have
    a common zero $(x, 0)$ with $x \in \QQ^N$ nonzero.
  \item \emph{Compilers and main theorem.}
    From $P$ we compute forms of degree $k - 1$.  By
    Proposition~\ref{prop:compilers}, they have no common zero $(x, 0)$
    with $x \in \QQ^N$ nonzero, and they vanish at some point $(d, 1)$
    with $d \in \ZZ^N$ exactly when $P$ has an integral zero.  The ideal
    $I_P$ is $J_0 \cap \ker\varphi_K$ intersected with the polynomial
    ring.  Its elements with at most $k$ terms are the recorders of zeros
    of $P$, so $\tinv(I_P) = k$ if $P$ has an integral zero, and
    $\tinv(I_P) = k + 1$ otherwise, since $(D_1 - 1)^k \in I_P$.  This
    is Theorem~\ref{thm:main}.
\end{itemize}

This section defines the recorders $\sigma_d$ and the notation the three steps share.

\begin{remark}\label{rem:comparison}
  The construction follows~\cite{BoegeHoferKahle2026} with the number of
  terms as a parameter.  The variables $S$, $T$ there become
  $X_1, \dots, X_{k-1}$, the trinomials $1 - SD^d - TD^{-d}$ become the
  recorders $\sigma_d$, the quadratic forms become forms of degree
  $k - 1$, with the exponential truncated accordingly, and $(D_1 - 1)^k$
  takes the role of the quadrinomial $\Omega$ in capping $\tinv(I_P)$ at
  $k + 1$.  For $k = 3$ the construction specializes to the one
  of~\cite{BoegeHoferKahle2026} in other coordinates (see Remark~\ref{rem:k3}).
\end{remark}

Fix $k\in \{4,5\}$ and an integer $N\geq 1$. Let $L = \QQ[X_1^{\pm1},\dots, X_{k-1}^{\pm1}, D_1^{\pm1},\dots, D_N^{\pm1}]$ be the Laurent polynomial ring and $R = \QQ[X_1,\dots,X_{k-1},D_1,\dots,D_N]$ the polynomial ring. For $d\in\ZZ^N$, we write $D^d \defas D_1^{d_1}\cdots D_N^{d_N}$. Put $X_0\defas 1$ and define for $d\in \ZZ^N$ the \emph{recorders}
\begin{equation*}
\sigma_d \defas \sum_{j=0}^{k-1}\varepsilon_jX_jD^{jd},
\end{equation*}
where $\varepsilon_j \defas (-1)^j\binom{k-1}{j}$. Explicitly we obtain
\begin{equation*}
    \sigma_d =\begin{cases}
        1 - 3X_1D^d + 3X_2D^{2d} - X_3D^{3d}, & \text{for }k = 4,\\
        1 - 4X_1D^d + 6X_2D^{2d} - 4X_3D^{3d} + X_4D^{4d}, & \text{for }k=5.
    \end{cases}
\end{equation*}
Each recorder $\sigma_d$ has exactly $k$ terms and stores $d$ in its exponent.

For $a \in \ZZ^{k-1}$ we write $X^a \defas X_1^{a_1}\cdots X_{k-1}^{a_{k-1}}$,
so that the Laurent monomials of $L$ are the $X^aD^d$ with
$a \in \ZZ^{k-1}$ and $d \in \ZZ^N$.  Every $g \in L$ is in a unique way
a sum $g = \sum_jc_jm_j$ with nonzero $c_j \in \QQ$ and pairwise
distinct Laurent monomials $m_j$.  We call this sum the \emph{reduced
form} of $g$.  The units of $L$ are the nonzero scalar multiples of Laurent monomials, so
multiplication by a unit does not change the number of terms.

Let $V$ be the $\QQ$-vector space with basis $v_0, v_1, \dots, v_N$.  We
identify $\QQ^N$ with the span of $v_1, \dots, v_N$ and write a vector
of $V$ as $d + zv_0$ with coordinates $d \in \QQ^N$ and $z \in \QQ$.

The coefficients $\varepsilon_j$ of the recorders are the coefficients
of the polynomial $(1 - t)^{k-1} = \sum_{j=0}^{k-1}\varepsilon_jt^j$.
Since $k \geq 3$, this polynomial and its derivative vanish at $t = 1$,
that is,
\begin{equation}\label{eq:moments}
  \sum_{j=0}^{k-1}\varepsilon_j = 0
  \qquad\text{and}\qquad
  \sum_{j=0}^{k-1}j\varepsilon_j = 0 .
\end{equation}

\section{The base ideal}\label{sec:base}

In Section~\ref{sec:basealgebra} we build the base ideal $J_0$ as in
the trinomial case~\cite{BoegeHoferKahle2026}, as the kernel of a
homomorphism from $L$ to a finite-dimensional local algebra $A_0$
chosen so that every recorder lies in the kernel.
Section~\ref{sec:membership} turns membership in $J_0$ into two
explicit conditions on the coefficients and exponents of a Laurent
polynomial.  Where~\cite{BoegeHoferKahle2026} solves these conditions
for trinomials with computer algebra, the classification here rests on
a lemma in Section~\ref{sec:gap} about relations among few monomials in
the units of $A_0$.  The lemma also determines the truncation degree
$e_k$.  The short elements of
$J_0$ are classified in Section~\ref{sec:shortbase}.
 
\subsection{The base algebra}\label{sec:basealgebra}
Let $B_1,\dots,B_{k-2}, C_1,\dots,C_N$ be variables and let $\mm$ be the
maximal ideal they generate in $\QQ[B_1,\dots,B_{k-2}, C_1,\dots,C_N]$.
Put $x_0 \defas 1$, $x_j \defas 1 + B_j$ for $1 \leq j \leq k-2$,
\[
  x_{k-1} \defas -\varepsilon_{k-1}^{-1} \sum_{j=0}^{k-2}\varepsilon_j x_j
  \qquad\text{and}\qquad
  \beta \defas \sum_{j=0}^{k-1}j\varepsilon_j x_j ,
\]
polynomials of degree at most one in $B_1, \dots, B_{k-2}$.  Let
$e_4 \defas 17$ and $e_5 \defas 36$.  The \emph{base algebra} is
\[
  A_0 \defas \QQ[B_1, \dots, B_{k-2}, C_1, \dots, C_N] \big/ \Bigl(
  \bigl(C_iC_l,\ C_i\beta : 1 \leq i \leq l \leq N\bigr) + \mm^{e_k} \Bigr).
\]
The truncation degree $e_k$ is chosen according to Lemma~\ref{lem:gap}
(see Remark~\ref{rem:truncation}) and makes $A_0$ a finite-dimensional
vector space over $\QQ$.
\begin{lemma}\label{lem:base_map_images}
  The elements $x_0,\dots,x_{k-1}$ and $1 + C_1, \dots, 1 + C_N$ are units in $A_0$.
\end{lemma}
\begin{proof}
  Let $\bar\mm$ be the image of $\mm$ in $A_0$. Since $\mm^{e_k}$ is contained in the defining ideal, every $m \in \bar\mm$ satisfies $m^{e_k} = 0$, and then $1 + m$ is a unit with inverse $\sum_{s=0}^{e_k-1}(-m)^s$. The elements $x_0 = 1$, $x_j = 1 + B_j$ for $1 \leq j \leq k-2$, and $1 + C_i$ for $1 \leq i \leq N$ are of this form. The constant term of $x_{k-1}$ is $-\varepsilon_{k-1}^{-1}\sum_{j=0}^{k-2}\varepsilon_j = 1$, because $\sum_{j=0}^{k-1}\varepsilon_j = 0$ by the first identity in~\eqref{eq:moments}. Hence $x_{k-1} = 1 + m$ with $m \in \bar\mm$ as well.
\end{proof}
Define a $\QQ$-algebra homomorphism $\Phi\colon L \to A_0$, 
\[ X_j \mapsto x_j \quad (1 \leq j \leq k-1), \qquad D_i \mapsto 1 + C_i \quad (1 \leq i \leq N).\]
By Lemma~\ref{lem:base_map_images} the images are units, so the map is well defined. The \emph{base ideal} is $J_0 \defas \ker \Phi$. Since $C_iC_l = 0$ in $A_0$ for all $i, l$, we have $(1 + C_i)^n = 1 + nC_i$ for every $n \in \ZZ$, and thus $\Phi(D^d) = 1 + \sum_{i=1}^N d_iC_i$ for $d \in \ZZ^N$. Hence the $\sigma_d$ are in $J_0$, since
\begin{align*}
  \Phi(\sigma_d) &= \sum_{j=0}^{k-1}\varepsilon_jx_j\Bigl(1 + j\sum_{i=1}^Nd_iC_i\Bigr)
  = \sum_{j=0}^{k-1}\varepsilon_jx_j + \beta\sum_{i=1}^Nd_iC_i =0. 
\end{align*}
The first sum vanishes by construction of $x_{k-1}$, and the second sum is zero, because $C_i\beta$ is zero in $A_0$.

\begin{lemma}\label{lem:sigma_d_in_J0}
  $\sigma_d\in J_0$ for every $d\in \ZZ^N$.
\end{lemma}

\subsection{Membership in the base ideal}
\label{sec:membership}

A Laurent polynomial $g$ lies in $J_0$ if and only if $\Phi(g) = 0$ in
$A_0$.  This subsection turns that equation into two explicit conditions
on the coefficients and exponents of $g$. The two conditions
correspond to the two kinds of basis elements of $A_0$ in
Lemma~\ref{lem:reduction}, monomials in $B_1, \dots, B_{k-2}$ and
products of $C_i$ with monomials in $B_1, \dots, B_{k-3}$. 

Since $(B_1, \dots, B_{k-2})^{e_k} \subseteq \mm^{e_k}$ maps to zero in $A_0$, the quotient map $\QQ[B_1, \dots, B_{k-2}] \to A_0$
extends to the power series ring $\QQ[[B_1, \dots, B_{k-2}]]$.  For
$a \in \ZZ^{k-1}$ put
\[
  \alpha_a \defas \prod_{j=1}^{k-1}x_j^{a_j},
\]
a unit of $\QQ[[B_1, \dots, B_{k-2}]]$ whose image in $A_0$ is
$\Phi(X^a)$.  For a Laurent monomial $m = X^aD^d$ this gives
\begin{equation}\label{eq:Phi_m}
  \Phi(m) = \alpha_a(1 + \sum_i d_iC_i).
\end{equation}

Substituting the definition of $x_{k-1}$ into $\beta$ gives
\begin{equation*}
  \beta = \sum_{j=1}^{k-2}b_jB_j, \qquad
  b_j \defas (j - k + 1)\varepsilon_j \neq 0,
\end{equation*}
since the constant term $\sum_jj\varepsilon_j$ vanishes
by~\eqref{eq:moments}. Then $\QQ[B_1, \dots, B_{k-2}]/(\beta)$ is a
polynomial ring in $B_1, \dots, B_{k-3}$, and reduction modulo $\beta$
is the homomorphism
\[
  \rho\colon \QQ[B_1, \dots, B_{k-2}] \to \QQ[B_1, \dots, B_{k-3}]
\]
which fixes $B_1, \dots, B_{k-3}$ and sends $B_{k-2}$ to
$\bar B_{k-2} \defas -b_{k-2}^{-1}\sum_{j=1}^{k-3}b_jB_j$, that is, to
$2B_1$ for $k = 4$ and to $3B_2 - 3B_1$ for $k = 5$.  Since $\rho$
substitutes a linear form without constant term, it extends to power
series.  In $A_0$ the relation $C_i\beta = 0$ gives
$C_if = C_i\,\rho(f)$ for every $f \in \QQ[[B_1, \dots, B_{k-2}]]$.
The \emph{reduced units} are $\bar x_j \defas \rho(x_j)$, and for
$a \in \ZZ^{k-1}$ we put
$\bar\alpha_a \defas \rho(\alpha_a) = \prod_{j=1}^{k-1}\bar x_j^{\,a_j}$.
Explicitly, the reduced units $\bar x_0, \dots, \bar x_{k-1}$ are
\begin{equation}\label{eq:reduced_units}
  \begin{gathered}
    1,\ 1 + B_1,\ 1 + 2B_1,\ 1 + 3B_1 \quad\text{for } k = 4, \\
    1,\ 1 + B_1,\ 1 + B_2,\ 1 - 3B_1 + 3B_2,\ 1 - 8B_1 + 6B_2 \quad\text{for } k = 5.
  \end{gathered}
\end{equation}
\begin{lemma}
\label{lem:reduction}
A $\QQ$-basis of $A_0$ consists of the monomials of degree less than $e_k$ in $B_1, \dots,
B_{k-2}$ together with the products of $C_i$ with the monomials of
degree at most $e_k - 2$ in $B_1, \dots, B_{k-3}$.
\end{lemma}
\begin{proof}
  Since $b_{k-2} \neq 0$, replacing the variable $B_{k-2}$ by
  $\beta = b_{k-2}B_{k-2} + \sum_{j=1}^{k-3}b_jB_j$ is an invertible
  linear change of variables of $\QQ[B_1, \dots, B_{k-2}, C_1, \dots, C_N]$,
  which preserves degrees and the ideal $\mm$.  In the variables
  $B_1, \dots, B_{k-3}, \beta, C_1, \dots, C_N$ the ideal defining $A_0$
  is generated by the monomials $C_iC_l$, $C_i\beta$ and all monomials of
  degree $e_k$, so the monomials outside it form a $\QQ$-basis of $A_0$.
  These are the monomials of degree less than $e_k$ in
  $B_1, \dots, B_{k-3}, \beta$ and the products of $C_i$ with the
  monomials of degree at most $e_k - 2$ in $B_1, \dots, B_{k-3}$.  The
  monomials of the first kind span the same space as the monomials of
  degree less than $e_k$ in $B_1, \dots, B_{k-2}$, namely the polynomials
  of degree less than $e_k$ in $B_1, \dots, B_{k-2}$, so the former may
  be replaced by the latter.
\end{proof}
With the basis in hand, the equation $\Phi(g) = 0$ separates into two parts.
\begin{lemma}
\label{lem:membership}
  Let $g = \sum_j c_jm_j \in L$ be in reduced form with $m_j = X^{a_j}D^{d_j}$. Then $g \in J_0$ if and only if
  \begin{align}
    \sum_j c_j\alpha_{a_j} &\in (B_1, \dots, B_{k-2})^{e_k}
    \quad\text{in } \QQ[[B_1, \dots, B_{k-2}]], \label{eq:B} \\
    \sum_j c_j\,d_{j,i}\,\bar\alpha_{a_j} &\in (B_1, \dots,
    B_{k-3})^{e_k-1} \quad\text{in } \QQ[[B_1, \dots, B_{k-3}]], \text{ for
    } i = 1, \dots, N. \label{eq:C}
  \end{align}
\end{lemma}
\begin{proof}
  By~\eqref{eq:Phi_m} and $C_i f = C_i\rho(f)$, we have
  \begin{align*}
    \Phi(g) &= \sum_j c_j\alpha_{a_j} \left(1 + \sum_i d_{j,i} C_i\right)\\
    &= \sum_j c_j \alpha_{a_j} + \sum_i C_i \sum_j c_j d_{j,i} \bar\alpha_{a_j}.
  \end{align*}
  The first sum lies in the span of the monomials in $B_1,\dots,B_{k-2}$ and the $i$th summand of the second sum in the span of the products of $C_i$ with the monomials in $B_1,\dots,B_{k-3}$. By Lemma~\ref{lem:reduction}, the first sum vanishes in $A_0$ if and only if~\eqref{eq:B} holds, and the $i$th summand of the second sum vanishes if and only if~\eqref{eq:C} holds for $i$.
\end{proof}

\subsection{Relations among few monomials in the units}
\label{sec:gap}
Conditions~\eqref{eq:B} and~\eqref{eq:C} are congruences modulo the
powers $e_k$ and $e_k - 1$ of the maximal ideal.  In this subsection we show that for Laurent polynomials with at most
$k$ terms the two congruences are equivalent to equalities in the power
series ring.

For power series
$h_1, \dots, h_r$ in one variable $y$ let
\[
\Wr(h_1, \dots, h_r) \defas \det\bigl(h_j^{(i)}\bigr)_{0 \leq i < r,\,1 \leq j \leq r}
\]
be their Wronskian, with $h^{(i)}$ the $i$th derivative. The truncation degrees $e_k$ are chosen from the bound of the following lemma.
\begin{lemma}\label{lem:gap}
  Let $p \geq 1$ and $r \geq 1$, let $\theta_1,\dots,\theta_p\in \QQ$, and let
  $f_1,\dots,f_r\in \QQ[[y]]$ be power series of the form
  $f_j = \prod_{l=1}^p (1 + \theta_l y)^{n_{j,l}}$ with $n_{j,l}\in \ZZ$.
  Then every nonzero $\QQ$-linear combination $F$ of $f_1,\dots,f_r$ satisfies
  \[
    \ord_0 F \;\leq\; (p-1)\binom{r}{2} + (r-1).
  \]
\end{lemma}
\begin{proof}
  The bound increases with $r$, since passing from $r$ to $r+1$ adds
  $(p-1)r + 1 > 0$.  We may therefore replace $f_1,\dots,f_r$ by a subfamily
  which is a basis of their span and assume that they are linearly independent
  over~$\QQ$.  Write $F = \sum_{j=1}^r c_jf_j$ with $c_j \in \QQ$.  After
  renumbering, $c_r \neq 0$.  The proof bounds the order at $0$ of the
  Wronskian $\Wr(f_1,\dots,f_r)$ from below by $\ord_0F - (r-1)$ and from
  above by $(p-1)\binom r2$, which together give the lemma.

  The Wronskian matrices of $f_1,\dots,f_{r-1},F$ and of $f_1,\dots,f_r$
  differ only in the last column.  Differentiation is $\QQ$-linear, so the
  last column $(F^{(i)})_{0 \leq i < r}$ of the first matrix is the
  combination of the columns $(f_j^{(i)})_{0 \leq i < r}$ of the second
  matrix with coefficients $c_j$.  A determinant is linear in its last
  column and vanishes when two columns are equal, so
  \begin{equation}\label{eq:wr_replace}
    \Wr(f_1,\dots,f_{r-1},F) = c_r\,\Wr(f_1,\dots,f_r).
  \end{equation}

  For the lower bound, put $o \defas \ord_0F$.  For $0 \leq i \leq r-1$ the
  derivative $F^{(i)}$ has order at least $o - i \geq o - (r-1)$.  Expanding
  the left-hand side of~\eqref{eq:wr_replace} along its last column writes it
  as $\sum_{i=0}^{r-1} \pm F^{(i)}M_i$ with minors $M_i \in \QQ[[y]]$, so
  \begin{equation}\label{eq:wr_lower}
    \ord_0\Wr(f_1,\dots,f_{r-1},F) \;\geq\; o - (r-1).
  \end{equation}

  For the upper bound, put $q \defas \prod_{l=1}^p(1 + \theta_l y)$, a
  polynomial of degree at most $p$ with $q(0) = 1$.  The logarithmic
  derivative of $f_j$ is
  \[
    \frac{f_j'}{f_j} = \sum_{l=1}^p \frac{n_{j,l}\theta_l}{1 + \theta_l y}
    = \frac{\pi_j}{q},
    \qquad
    \pi_j \defas \sum_{l=1}^p n_{j,l}\theta_l\prod_{l' \neq l}(1 + \theta_{l'}y),
  \]
  and $\pi_j$ is a polynomial of degree at most $p-1$.  By induction on $i$
  we have $f_j^{(i)} = f_jR_{i,j}/q^i$ with $R_{0,j} = 1$ and
  \[
    R_{i+1,j} = \pi_jR_{i,j} + qR_{i,j}' - i\,q'R_{i,j},
  \]
  a polynomial of degree at most $(p-1)(i+1)$.  Hence
  \[
    \bigl(f_j^{(i)}\bigr)_{i,j}
    = \diag\bigl(1, q^{-1}, \dots, q^{-(r-1)}\bigr)\,
      \bigl(R_{i,j}\bigr)_{i,j}\,\diag(f_1, \dots, f_r),
  \]
  and taking determinants gives
  \[
    \Wr(f_1, \dots, f_r)
    = q^{-\binom r2}\,\det\bigl(R_{i,j}\bigr)_{0 \leq i < r,\,1 \leq j \leq r}\,
      \prod_{j=1}^r f_j .
  \]
  The Wronskian of power series which are linearly independent over $\QQ$ is
  nonzero~\cite[Theorem~2]{BostanDumas2010}, so $\det(R_{i,j}) \neq 0$.  Row
  $i$ of this matrix consists of polynomials of degree at most $(p-1)i$, so
  $\det(R_{i,j})$ has degree at most
  $\sum_{i=0}^{r-1}(p-1)i = (p-1)\binom r2$.  The order at $0$ of a nonzero
  polynomial is at most its degree, and $q$ and the $f_j$ are units of
  $\QQ[[y]]$.  Therefore
  \begin{equation}\label{eq:wr_upper}
    \ord_0\Wr(f_1,\dots,f_r) = \ord_0\det(R_{i,j}) \;\leq\; (p-1)\binom r2 .
  \end{equation}

  By~\eqref{eq:wr_replace} and $c_r \neq 0$ the two
  Wronskians have the same order, so \eqref{eq:wr_lower}
  and~\eqref{eq:wr_upper} give $o - (r-1) \leq (p-1)\binom r2$.
\end{proof}
\begin{remark}\label{rem:wronskian_method}
  The proof is the Wronskian method of Brownawell and
  Masser~\cite{BrownawellMasser1986} for vanishing sums in function
  fields, applied to the linear relation between $f_1, \dots, f_r$ and
  $F$.  The lower bound~\eqref{eq:wr_lower} corresponds to
  \cite[Lemma~2]{BrownawellMasser1986} at the place $0$ of $\QQ(y)$.
  The factor $q^{-\binom r2}$ and the degree bound for $\det(R_{i,j})$
  correspond to the same lemma at the zeros of $q$ and at $\infty$,
  respectively.  Where Brownawell and Masser sum such bounds over all
  places, the proof above uses only that the order at $0$ of the
  nonzero polynomial $\det(R_{i,j})$ is at most its degree.
\end{remark}

\begin{remark}\label{rem:truncation}
  Conditions~\eqref{eq:B} and~\eqref{eq:C} for an element with at most
  $k$ terms concern $r \leq k$ monomials in the $p \leq k - 1$ units
  $x_1, \dots, x_{k-1}$ and $\bar x_1, \dots, \bar x_{k-1}$, respectively.
  For $p = k - 1$ and $r = k$ the bound of Lemma~\ref{lem:gap} is
  $(k-2)\binom{k}{2} + (k-1)$, that is, $15$ for $k = 4$ and $34$
  for $k = 5$.  Condition~\eqref{eq:C} is a congruence modulo the
  $(e_k - 1)$st power, so the corollary below needs $e_k - 1 > 15$ for
  $k = 4$ and $e_k - 1 > 34$ for $k = 5$.  This is the choice $e_4 = 17$ and
  $e_5 = 36$.
\end{remark}
We can now characterize the membership of elements with at most $k$ terms in the base ideal by two identities in the power series ring.
\begin{corollary}\label{cor:exactconditions}
  Let $g = \sum_{j=1}^r c_j m_j$ be in reduced form with at most $k$ terms and $m_j = X^{a_j}D^{d_j}$. Then~\eqref{eq:B} and~\eqref{eq:C} hold if and only if
  \begin{gather*}
    \sum_j c_j\alpha_{a_j} = 0 \quad\text{in } \QQ[[B_1, \dots, B_{k-2}]], \\
    \sum_j c_j d_{j,i}\bar\alpha_{a_j} = 0 \quad\text{in } \QQ[[B_1, \dots, B_{k-3}]]
    \quad\text{for } i = 1, \dots, N.
  \end{gather*}
\end{corollary}
\begin{proof}
  Assume~\eqref{eq:B} and~\eqref{eq:C}, and fix $i \in \{1, \dots, N\}$. Write the left-hand sides of~\eqref{eq:B} and~\eqref{eq:C} as sums of homogeneous polynomials in the $B$ variables
  \begin{align*}
    F^B \defas \sum_j c_j \alpha_{a_j} &= \sum_j c_j \prod_{s=1}^{k-1}x_s^{a_{j,s}}\\
    &= \sum_{l\geq e_k}  F_l^B, 
  \end{align*}
  and 
  \begin{align*}
    F^C \defas \sum_j c_j d_{j,i} \bar\alpha_{a_j} &= \sum_j c_j d_{j,i} \prod_{s=1}^{k-1} \bar x_s^{a_{j,s}}\\
    &= \sum_{l\geq e_k-1} F_l^C,
  \end{align*}
  where $F_l^B$ and $F_l^C$ are homogeneous polynomials of degree $l$. The terms of degree less than $e_k$ in $F^B$ and less than $e_k - 1$ in $F^C$ vanish by~\eqref{eq:B} and~\eqref{eq:C}.

  For $\theta \in \QQ^{k-2}$, the substitution $(B_1,\dots,B_{k-2}) = (\theta_1 t, \dots, \theta_{k-2}t)$ is a homomorphism of power series $\QQ[[B_1,\dots,B_{k-2}]]\to \QQ[[t]]$, which we also apply to the subring $\QQ[[B_1,\dots,B_{k-3}]]$. It is well defined because the coefficient of $t^l$ in the image of a power series $G = \sum_\gamma g_\gamma B^\gamma$ is the finite sum
  $\sum_{|\gamma| = l} g_\gamma\theta^\gamma$, since every $B_s$ is sent to
  a multiple of $t$. It sends $x_s$ to $1 + g_s(\theta)t$ and $\bar x_s$ to $1 + h_s(\theta)t$, for the linear forms $g_s \defas x_s - 1$ and $h_s \defas \bar x_s - 1$ in $B_1, \dots, B_{k-2}$. In particular, the images of $F^B$ and $F^C$ satisfy the hypothesis of Lemma~\ref{lem:gap} and
  \[ F^B \mapsto \sum_{l\geq e_k} F_l^B(\theta)t^l, \qquad F^C \mapsto \sum_{l\geq e_k-1} F_l^C(\theta)t^l.\]
  The images are linear combinations of $r \leq k$ products of powers of $p \leq k - 1$ units of the form $1 + \theta y$, and the bound of Lemma~\ref{lem:gap} is increasing in $p$ and $r$. We have chosen $e_k$ so that $e_k -1 > (k-2)\binom{k}{2} + (k-1)$, so Lemma~\ref{lem:gap} implies that the images are zero. In particular, $F_l^B(\theta) =0$ and $F_l^C(\theta) =0$ for all $l$ and all $\theta \in \QQ^{k-2}$. Polynomials that vanish on $\QQ^{k-2}$ are zero, so $F^B=0$ and $F^C =0$.
\end{proof}
\begin{remark} \label{rem:eqBC_frac}
  The two identities hold equivalently in $\QQ(B_1, \dots, B_{k-2})$ and
  $\QQ(B_1, \dots, B_{k-3})$.  Choose an integer $n \geq 0$ with
  $a_{j,s} + n \geq 0$ for all $j$ and $s$.  Then
  \[
    f \defas (x_1 \cdots x_{k-1})^n F^B
    = \sum_j c_j \prod_{s=1}^{k-1} x_s^{a_{j,s} + n}
  \]
  is a polynomial in $B_1, \dots, B_{k-2}$.  In the power series ring,
  the product $x_1 \cdots x_{k-1}$ is invertible because its constant
  term is $1$.  In the field of rational functions, the product is
  invertible because it is nonzero.  In both rings, $F^B = 0$ is therefore
  equivalent to $f = 0$.  The same argument applies to $F^C$ with the
  reduced units $\bar x_1, \dots, \bar x_{k-1}$ in place of
  $x_1, \dots, x_{k-1}$.
\end{remark}
The first identity of Corollary~\ref{cor:exactconditions} is a vanishing
sum of monomials in the units $x_1, \dots, x_{k-1}$.  The units
$x_1, \dots, x_{k-2}$ are the variables $1 + B_1, \dots, 1 + B_{k-2}$, and
$x_{k-1}$ is a polynomial of degree one in them with all coefficients
nonzero.  Such a sum is therefore a relation among monomials in $q = k - 2$
variables and one polynomial $\ell$ of degree one with nonzero
coefficients.  The following proposition classifies these relations
when they have at most $q + 2$ terms.

\begin{proposition}
\label{prop:exact}
  Let $q \geq 0$, let $y_1, \dots, y_q$ be variables, and let $\ell =
  c_0 + c_1y_1 + \dots + c_qy_q$ with $c_0, \dots, c_q \in \QQ^\times$.
  Let $r\geq 1$, let $(a_j, b_j) \in \ZZ^q \times \ZZ$ for $1 \leq j \leq r$ be pairwise distinct, and let $\Lambda_1, \dots, \Lambda_r \in \QQ^\times$ satisfy
  \[
    \sum_{j=1}^r\Lambda_jy^{a_j}\ell^{b_j} = 0 \quad\text{in } \QQ(y_1,
    \dots, y_q) .
  \]
  \begin{enumerate}
    \item[(i)] Then $r \geq q + 2$.
    \item[(ii)] If $q \geq 1$ and $r = q + 2$, then there are
      $(a, b) \in \ZZ^q \times \ZZ$ and $\lambda \in \QQ^\times$ such
      that the $q + 2$ terms $\Lambda_jy^{a_j}\ell^{b_j}$ are, in some
      order,
      \[
        \lambda c_0\,y^a\ell^b, \qquad
        \lambda c_i\,y_iy^a\ell^b \quad (1 \leq i \leq q), \qquad
        -\lambda\,y^a\ell^{b+1}.
      \]
  \end{enumerate}
\end{proposition}

\begin{proof}
  Let $a \in \ZZ^q$ and $b \in \ZZ$ be the coordinatewise minima of the exponents $a_1, \dots, a_r$ and $b_1, \dots, b_r$. Dividing the relation by $y^a\ell^b$, we may assume that all exponents are nonnegative with minimum $0$ in each of the $q+1$ coordinates. The normalized relation is then an identity in $\QQ[y_1,\dots,y_q]$.

  Let $G_i\defas \{j : a_{j,i}=0\}$ for $1\leq i \leq q$ be the set of terms free of $y_i$, and let $G_0\defas \{j : b_j =0\}$ be the set of terms free of $\ell$. By the normalization above, every $G_i$ is nonempty. The terms in $G_i$ have exponent $0$ in one coordinate, so their exponents in the other $q$ coordinates are pairwise distinct. By induction on $q\geq 0$ we prove~(i) together with the following claim for $q\geq 1$,
  \begin{equation}\label{eq:G_i}
    \text{ in normalized form, }|G_i| \geq q + 1 \text{ for every }0 \leq i \leq q.
  \end{equation}
  For $q=0$, the relation is $\sum_j\Lambda_j c_0^{b_j} =0$ with distinct $b_j$. If $r = 1$, it reads $\Lambda_1c_0^{b_1} = 0$, which is false since $\Lambda_1, c_0 \neq 0$.  So $r \geq 2$, which is~(i) for $q = 0$.
  
  Let $q\geq 1$ and assume~(i) holds for all relations in $q-1$ variables. For every $1\leq i\leq q$, we define $\pi_i\colon \QQ[y_1,\dots,y_q] \to \QQ[y_{i'} : i' \neq i]$, $y_i \mapsto 0$. It is a ring homomorphism with the following properties: 
  \begin{itemize}
  \item $\pi_i(\ell) = c_0 + \sum_{i'\neq i}c_{i'}y_{i'} \asdef \ell'$. 
  \item If $j\notin G_i$, $y_i$ divides $y^{a_j}$ and therefore $\pi_i(y^{a_j}\ell^{b_j}) =0$.
  \item If $j \in G_i$, $\pi_i(y^{a_j}\ell^{b_j}) = y'^{a'_j}\ell'^{b_j}$, where $a'_j\in \NN^{q-1}$ is $a_j$ with the $i$th coordinate deleted and $y'$ stands for the remaining variables. 
  \end{itemize}
  Applying $\pi_i$ to the relation gives
  \[ \sum_{j \in G_i} \Lambda_j y'^{a'_j}\ell'^{b_j} =0 \quad \text{in }\QQ[y_{i'} : i' \neq i]\subseteq \QQ(y_{i'} : i' \neq i).\]
  This is a relation as in the hypothesis with $q-1$ variables, the affine form $\ell'$, and $|G_i|$ terms. By~(i), $|G_i|\geq q+1$.
  Let $\pi_0\colon \QQ[y_1,\dots,y_q]\to \QQ[y_1,\dots,y_{q-1}]$,
  \begin{align*}
    y_i &\mapsto y_i \quad \text{for } i = 1, \dots, q-1,\\
    y_q &\mapsto \ell'' \defas - \frac{1}{c_q} \left(c_0 + \sum_{i=1}^{q-1}c_iy_i \right).
  \end{align*}
  It is a ring homomorphism with the following properties:
  \begin{itemize}
    \item $\pi_0(\ell) = c_0 + \sum_{i<q}c_iy_i + c_q \ell'' =0$.
    \item If $j \notin G_0$, then $\pi_0(y^{a_j}\ell^{b_j}) = \pi_0(y^{a_j})\cdot 0 =0$.
    \item If $j \in G_0$, then $\pi_0(y^{a_j}\ell^{b_j}) = y''^{a''_j}\ell''^{a_{j,q}}$, where $a''_j = (a_{j,1},\dots,a_{j,q-1})$ and $y'' = (y_1,\dots,y_{q-1})$. 
  \end{itemize}
  Applying $\pi_0$ to the relation gives
  \[\sum_{j \in G_0}\Lambda_j y''^{a_j''}\ell''^{a_{j,q}}=0 \quad \text{in }\QQ[y_1,\dots,y_{q-1}].\]
  Again this is a relation as in the hypothesis with $q-1$ variables, the affine form $\ell''$, and $|G_0|$ terms, so by~(i), $|G_0| \geq q + 1$. Hence, we have proved~\eqref{eq:G_i}.  

  Now let $q\geq 1$ and suppose $r\leq q+1$. By~\eqref{eq:G_i} each of the $q+1$ sets $G_0,\dots,G_q$ has at least $q+1\geq r$ elements, so each is all of $\{1,\dots,r\}$. This means $a_{j,i}=0$ for all $i,j$ and $b_j =0$ for all $j$. Since the terms are distinct, we must have $r=1$. But this implies $\Lambda_1 =0$, which is false. So $r\geq q+2$ for all $q$, which is~(i). This completes the induction. 

  For~(ii) let $q\geq 1$ and $r = q+2$ in normalized form. By~\eqref{eq:G_i} each $|G_i|\geq q+1 = r-1$, so each $G_i$ misses at most one term. Since the exponents are distinct, at most one term lies in all of the $G_i$, so at least $q+1$ terms are missed by some $G_i$. Hence the $q+1$ sets miss $q+1$ pairwise distinct terms, one each, and the relation is
  \[\Lambda + \sum_{i=1}^q\Lambda_i y_i^{n_i} + \Lambda_0 \ell^{n_0} =0, \qquad n_0, \dots, n_q\geq 1, \ \Lambda, \Lambda_0, \dots, \Lambda_q\in \QQ^\times.\]
  Fix $i\in \{1,\dots,q\}$ and substitute $y_{i'}=0$ for $i'\neq i$. That is a ring homomorphism to $\QQ[y_i]$ mapping the relation above to
  \[\Lambda + \Lambda_iy_i^{n_i} + \Lambda_0(c_0 + c_iy_i)^{n_0} =0 \quad \text{in }\QQ[y_i].\]
  By the binomial theorem $(c_0 + c_iy_i)^{n_0}$ has nonzero coefficients exactly in the degrees $0,1,\dots,n_0$. On the other hand, $-\Lambda - \Lambda_iy_i^{n_i}$ has nonzero coefficients in the degrees $0$ and $n_i$. The relation forces $n_0=1$ and $n_i =1$, and comparing coefficients gives $\Lambda = -\Lambda_0c_0$ and $\Lambda_i = -\Lambda_0c_i$. Since $i$ was arbitrary, $\Lambda_i = -\Lambda_0c_i$ for all
  $1 \leq i \leq q$.  With $\lambda \defas -\Lambda_0$, the terms of the
  normalized relation are
  \[
    \lambda c_0, \qquad \lambda c_iy_i \quad (1 \leq i \leq q), \qquad
    -\lambda\ell .
  \]
  The normalization divided the original relation by $y^a\ell^b$, so the
  original terms are these terms times $y^a\ell^b$, which is~(ii).
\end{proof}

\subsection{The short elements of the base ideal}
\label{sec:shortbase}
The next lemma is the last ingredient for the description of the short
elements of $J_0$. 
\begin{lemma}
\label{lem:honest}
  Let $d_0, \dots, d_{k-1} \in \ZZ^N$, $c \in \QQ^\times$, and $g \defas
  c\sum_{j=0}^{k-1}\varepsilon_jX_jD^{d_j}$.  Then $g \in J_0$ if and only
  if $d_j = d_0 + jd$ for $0 \leq j \leq k - 1$ and some $d \in \ZZ^N$,
  that is, if and only if $g = c\,D^{d_0}\sigma_d$.
\end{lemma}
\begin{proof}
  In the notation of Lemma~\ref{lem:membership}, the $j$th term of $g$ has $c_j = c\varepsilon_j$ and $\alpha_{a_j} = x_j$, so condition~\eqref{eq:B} is $c\sum_j \varepsilon_j x_j =0$ and holds for all $d_0, \dots, d_{k-1} \in \ZZ^N$. Let $\mathcal{A}$ be the space of polynomials of degree at most one in $B_1,\dots,B_{k-3}$, and let
  \[\Theta\colon \QQ^k \to \mathcal{A}, \qquad \delta \mapsto \sum_{j=0}^{k-1}\varepsilon_j \delta_j \bar x_j.\]
  The left-hand side of~\eqref{eq:C} for the coordinate $i$ is $c\, \Theta(d_{0,i},\dots,d_{{k-1},i})\in \mathcal{A}$, which lies in $(B_1,\dots,B_{k-3})^{e_k-1}$ only if it is zero, since $e_k - 1 \geq 2$. So $g \in J_0$ if and only if $(d_{0,i},\dots,d_{k-1,i})\in \ker \Theta$ for every $i$. Since $\bar x_0,\dots,\bar x_{k-3}$ are $1,1 + B_1, \dots,1 + B_{k-3}$, they span $\mathcal{A}$, and since the $\varepsilon_j$ are nonzero, $\Theta$ is surjective. The kernel is two-dimensional. It contains $\mathbf 1 \defas (1,\dots,1)$ and $\mathbf j \defas (0,1,\dots,k-1)$, because 
  \[\Theta(\mathbf 1) = \sum_j\varepsilon_j \bar x_j = \rho\Bigl(\sum_j\varepsilon_j x_j\Bigr) = 0  \quad \text{and}\quad \Theta(\mathbf j) = \sum_j j \varepsilon_j \bar x_j = \rho(\beta) = 0 .\]
  The first sum vanishes by the definition of $x_{k-1}$ and the second because $\rho$ kills $\beta$. The two vectors $\mathbf 1$ and $\mathbf j$ are linearly independent, so
  \[\ker \Theta = \{ \delta_0 \mathbf 1 + \delta \mathbf j : \delta_0, \delta \in \QQ\}\]
  consists of the arithmetic progressions with $j$th coordinate $\delta_0 + j \delta$. For $(d_{0,i},\dots,d_{k-1,i}) \in \ker\Theta$ the difference $\delta = d_{1,i} - d_{0,i}$ is an integer, so $g \in J_0$ if and only if $d_j = d_0 + jd$ for all $j$ with $d \defas d_1 - d_0 \in \ZZ^N$. 
\end{proof}
Finally we can classify the elements in $J_0$ with at most $k$ terms.
\begin{theorem}\label{thm:base}
  The nonzero elements of $J_0$ with at most $k$ terms are, up to units of $L$, exactly the following: 
   \begin{enumerate}
    \item[(a)] the elements $\sum_jc_jD^{d_j}$ of $\QQ[D_1^{\pm1}, \dots,
      D_N^{\pm1}]$ with at most $k$ terms, $\sum_jc_j = 0$ and
      $\sum_jc_jd_j = 0$;
    \item[(b)] the recorders $\sigma_d$ with $d \in \ZZ^N$.
  \end{enumerate}
\end{theorem}
\begin{proof}
The elements of type~(a) have $\alpha_{a_j} = \bar\alpha_{a_j}=1$, so~\eqref{eq:B} and~\eqref{eq:C} reduce to $\sum_j c_j =0$ and $\sum_{j}c_jd_{j,i} = 0$ for $i = 1,\dots,N$, which hold by assumption. Hence these elements lie in $J_0$ by Lemma~\ref{lem:membership}. Moreover, $\sigma_d \in J_0$ by Lemma~\ref{lem:sigma_d_in_J0}.   

Conversely, let $g = \sum_j c_j m_j\in J_0$ be in reduced form with at most $k$ terms. We group the terms by their $X$-exponent vectors $a_j\in \ZZ^{k-1}$. For a group $G$ we put $\Lambda_G \defas \sum_{j\in G}c_j$ and $\delta_G \defas \sum_{j\in G}c_jd_j\in \QQ^N$ and write $\alpha_G$ and $\bar\alpha_G$ for the common values of $\alpha_{a_j}$ and $\bar\alpha_{a_j}$ on $G$. Since $g \in J_0$, Lemma~\ref{lem:membership}, Corollary~\ref{cor:exactconditions} and Remark~\ref{rem:eqBC_frac} give $\sum_G\Lambda_G\alpha_G = 0$ in $\QQ(B_1, \dots, B_{k-2})$ and
$\sum_G\delta_{G,i}\bar\alpha_G = 0$ in $\QQ(B_1, \dots, B_{k-3})$ for
$i = 1, \dots, N$.

Suppose first that some $\Lambda_G$ is nonzero.  The identity
$\sum_G\Lambda_G\alpha_G = 0$ is a vanishing sum of at most $k$ distinct
monomials in $x_1, \dots, x_{k-2}$ and $\ell = x_{k-1}$ with coefficients
$\Lambda_G$, so Proposition~\ref{prop:exact} applies to the groups with
$\Lambda_G \neq 0$, with $q = k - 2$, $y_i = x_i$ and
$\ell = x_{k-1} = -\varepsilon_{k-1}^{-1}\sum_{j=0}^{k-2}\varepsilon_jx_j$,
whose coefficients are nonzero.  Part~(i) gives at least $k$ groups with
$\Lambda_G \neq 0$, and $g$ has at most $k$ terms, so there are exactly
$k$ groups, each a single term. By part~(ii), with its scalar written as
$-c\,\varepsilon_{k-1}$ for some $c \in \QQ^\times$, there is
$a \in \ZZ^{k-1}$ such that the terms $\Lambda_G\alpha_G$ are
$c\,\varepsilon_jx_j\alpha_a$ for $0 \leq j \leq k-1$.  Let $e_0 \defas 0$
and let $e_1, \dots, e_{k-1}$ be the unit vectors of $\ZZ^{k-1}$.  Then
$x_j\alpha_a = \alpha_{a+e_j}$, so the exponent vectors of the terms are
$a + e_0, \dots, a + e_{k-1}$ and their coefficients are
$c\varepsilon_0, \dots, c\varepsilon_{k-1}$. After renumbering the terms by $j =0,\dots,k-1$,
\[ g = c\sum_{j=0}^{k-1} \varepsilon_j X^{a + e_j}D^{d_j} = X^a g', \qquad
   g' \defas c \sum_{j=0}^{k-1}\varepsilon_j X_j D^{d_j}.\]
Since $X^a$ is a unit of $L$, $g'\in J_0$. By Lemma~\ref{lem:honest}, $d_j = d_0 + jd$ for some $d\in \ZZ^N$ and
\[g = \left( c X^a D^{d_0}\right) \sigma_d,\]
which is of type~(b). 

Now suppose all $\Lambda_G$ vanish. Every group has at least two terms, because otherwise $\Lambda_G = c_j \neq 0$. So there are one or two groups, since $k \in \{4,5\}$. Suppose there are two, $G_1$ and $G_2$. Let the $X$-exponents be $a^{(1)}\neq a^{(2)}$. The second identity is
\begin{equation}\label{eq:C_cond}
  \delta_{G_1,i}\bar\alpha_{G_1} + \delta_{G_2,i}\bar\alpha_{G_2} = 0, \qquad i = 1,\dots,N.
\end{equation}
We claim that $\bar\alpha_{G_1}/\bar\alpha_{G_2}$ is not a constant. Write $\bar\alpha_{G_1}/\bar\alpha_{G_2} = \prod_{j=1}^{k-1} \bar x_j^{n_j}$ for $n = a^{(1)}-a^{(2)}\neq 0$. By~\eqref{eq:reduced_units}, the reduced units
$\bar x_1, \dots, \bar x_{k-1}$ are pairwise distinct polynomials of
degree one in $\QQ[B_1, \dots, B_{k-3}]$ with constant term $1$.  A
polynomial of degree one is irreducible, hence prime, since
$\QQ[B_1, \dots, B_{k-3}]$ is factorial.  The units of this ring are the
nonzero constants, and two polynomials with constant term $1$ that
differ by a constant factor are equal.  Hence
$\bar x_1, \dots, \bar x_{k-1}$ are primes, no two of which differ by a
unit.  Since $\prod_{j=1}^{k-1} \bar x_j^{n_j} = \prod_{n_j > 0} \bar x_j^{n_j} / \prod_{n_j < 0} \bar x_j^{-n_j}$, unique factorization implies that the quotient is constant only if $n =0$. 
Now~\eqref{eq:C_cond} implies $\delta_{G_1} = \delta_{G_2} =0$, since $\bar\alpha_{G_1}/\bar\alpha_{G_2}$ is not constant. One group has exactly two terms, since $k\in \{4,5\}$. Let $cX^aD^{d}$ and $c'X^aD^{d'}$, $c, c' \neq 0$, $d \neq d'$, be the two terms of this group.
Now, $\Lambda_G = c + c' =0$ forces $c' =-c$, so the group is $cX^a(D^d - D^{d'})$. Then $\delta_G = c(d-d')\neq 0$, contradicting $\delta_{G_1} = \delta_{G_2} =0$. Hence, only the case of one group is left, that is, $g$ is a monomial times an element $\sum_j c_j D^{d_j}$ of $\QQ[D_1^{\pm 1},\dots, D_N^{\pm 1}]$. Write $g = X^ah$ with
   $h = \sum_jc_jD^{d_j} \in \QQ[D_1^{\pm1}, \dots, D_N^{\pm1}]$.  Then
   $h \in J_0$, and for $h$ conditions~\eqref{eq:B} and~\eqref{eq:C} read $\sum_jc_j = 0$
   and $\sum_jc_jd_j = 0$, so $h$ is an element of type~(a) and $g$ is the
   unit $X^a$ times $h$.
\end{proof}
In particular, $J_0$ contains no monomial and no binomial.  Monomials
are units of $L$ and $J_0$ is proper, and a binomial $c_1D^{d_1} +
c_2D^{d_2}$ of type~(a) would have $c_2 = -c_1$ and then
$c_1(d_1 - d_2) = 0$, so $d_1 = d_2$.

\begin{remark}\label{rem:six_terms}
  The construction of this section does not extend to $k \geq 6$.  The
  base algebra and the homomorphism $\Phi$ can be defined in the same way
  for every $k \geq 3$ and every truncation degree, but for $k \geq 6$
  the classification of Theorem~\ref{thm:base} fails.  The polynomial
  \[
    (X_1^2 - X_2)(D_1 - 1)^2
  \]
  has six terms and lies in the kernel of $\Phi$, because
  $\Phi(D_1 - 1)^2 = C_1^2 = 0$, and it is neither of type~(a) nor of
  type~(b).  It also lies in the kernel of the homomorphism $\varphi_K$
  of Section~\ref{sec:target} for every choice of the forms, since
  $\varphi_K$ sends $X_1^2$ and $X_2$ to the same element.  The ideal
  $I_P$ would therefore contain a polynomial with six terms for every
  $P$.  For $k \geq 6$ we prove Theorem~\ref{thm:fixed_k} with the
  product construction of Section~\ref{sec:fixed_k} instead.
\end{remark}

\section{The target algebra}\label{sec:target}
For each $d \in \ZZ^N$ the base ideal contains the $k$-nomial $\sigma_d$,
the recorder of $d$.  This section imposes conditions on $d$.  Given forms
$K_1, \dots, K_M$ of degree $k - 1$ on $V$, we construct a
finite-dimensional algebra $A_K$ and a homomorphism
$\varphi_K\colon L \to A_K$.  By Corollary~\ref{cor:target}, $\sigma_d$
lies in $\ker\varphi_K$ if and only if the forms have the common zero
$d + v_0$.  Intersecting $J_0$ with $\ker\varphi_K$
therefore keeps exactly the recorders of common zeros. Proposition~\ref{prop:targetkernel} describes the elements with at most
$k$ terms in $\ker\varphi_K$. In Section~\ref{sec:main} we compile $P$ into forms of degree $k - 1$
without nonzero common zeros in $\QQ^N$, so that only recorders survive
the intersection, and such that some recorder survives if and only if
$P$ has an integral zero. We first define the algebra from the forms, then the homomorphism, and
then compute its kernel on elements with at most $k$ terms.

A \emph{form of degree $k - 1$ on $V$} is a homogeneous polynomial of
degree $k - 1$ in the coordinates $d_1, \dots, d_N, z$, viewed as a
function $K\colon V \to \QQ$.  In characteristic zero it has a unique \emph{polarization}, a symmetric
$(k-1)$-linear form $\widehat K$ on $V$ with
$\widehat K(v, \dots, v) = K(v)$ for all
$v \in V$~\cite[Sections~9.12 and~9.18]{Greub1978}.  For
$u_1, \dots, u_{k-1} \in V$, expanding
$K(s_1u_1 + \dots + s_{k-1}u_{k-1})$ by multilinearity shows that
$\widehat K(u_1, \dots, u_{k-1})$ is $1/(k-1)!$ times the coefficient
of $s_1\cdots s_{k-1}$.

Let $K_1, \dots, K_M$ be forms of degree $k - 1$ on $V$ and
$\widehat K_1, \dots, \widehat K_M$ their polarizations.  Let
$\Sym^\bullet V = \bigoplus_{i \geq 0}\Sym^iV$ be the symmetric algebra
of $V$, the polynomial ring $\QQ[v_0, v_1, \dots, v_N]$ in the basis
vectors of $V$ graded by degree, and let $\Sym^{\geq k}V \defas
\bigoplus_{i \geq k}\Sym^iV$.  By the universal property of the
symmetric power, the symmetric $(k-1)$-linear forms $\widehat K_1,
\dots, \widehat K_M$ induce a linear map
\[
  \kappa_K \colon \Sym^{k-1}V \to \QQ^M, \qquad u_1\cdots u_{k-1} \mapsto
  \bigl(\widehat K_l(u_1, \dots, u_{k-1})\bigr)_{l = 1, \dots, M} ,
\]
see~\cite[Section~9.2]{Greub1978}, and we let $N_K \defas \ker\kappa_K
\subseteq \Sym^{k-1}V$.  Since products of $N_K$ with elements of
positive degree lie in $\Sym^{\geq k}V$, the sum $\Sym^{\geq k}V + N_K$
is an ideal, and we define the \emph{target algebra}
\[
  A_K \defas \Sym^\bullet V \big/ \bigl(\Sym^{\geq k}V + N_K\bigr)
  = \QQ \oplus V \oplus \Sym^2V \oplus \dots \oplus \Sym^{k-2}V \oplus
  \Sym^{k-1}V/N_K .
\]
It is a commutative, graded, finite-dimensional, and local algebra with
homogeneous maximal ideal $\nn$, the sum of the components of positive
degree, and $\nn^k = 0$ because a product of $k$ elements of positive
degree has degree at least $k$. The forms are visible in the top degree of $A_K$.

\begin{lemma}
\label{lem:topdegree}
  For $v \in V$, $v^{k-1} \in A_K$ is zero if and only if
  $K_1(v) = \dots = K_M(v) = 0$.
\end{lemma}
\begin{proof}
  The component of degree $k - 1$ of $A_K$ is $\Sym^{k-1}V/N_K$, and
  since $N_K = \ker\kappa_K$, the map $\kappa_K$ induces an injective
  linear map $\Sym^{k-1}V/N_K \to \QQ^M$.  It sends the class of
  $v^{k-1}$ to $\kappa_K(v^{k-1}) = \bigl(\widehat K_l(v, \dots,
  v)\bigr)_l = \bigl(K_l(v)\bigr)_l$, which is zero if and only if all
  $K_l(v)$ vanish.
\end{proof}

To map the multiplicative structure of $L$ to the additive structure
of $V$, we use a truncated exponential. For $v \in V$ put
\[
  \Exp(v) \defas \sum_{i=0}^{k-1}\frac{v^i}{i!} \in A_K .
\]
Since products of degree at least $k$ vanish, the binomial formula gives
$\Exp(v + v') = \Exp(v)\Exp(v')$, and $\Exp(v)$ is a unit with inverse
$\Exp(-v)$. 

The homomorphism from the Laurent ring to the target algebra which
imposes the equations on the exponents of the $\sigma_d$ is
\[
  \varphi_K \colon L \to A_K, \qquad
  X_j \mapsto \Exp(jv_0) \quad (1 \leq j \leq k - 1), \qquad
  D_i \mapsto \Exp(v_i) \quad (1 \leq i \leq N).
\]
It exists because the images are units.  For a Laurent monomial
$m = X^aD^d$ we call
\[
  \omega(m) \defas d + \bigl(a_1 + 2a_2 + \dots + (k-1)a_{k-1}\bigr)v_0 \in V
\]
the \emph{log} of $m$.  Since $\Exp(v + v') = \Exp(v)\Exp(v')$, we have
$\varphi_K(m) = \Exp(\omega(m))$.  For $g = \sum_jc_jm_j$ in
reduced form we write $\omega_j \defas \omega(m_j)$, and then
\begin{equation}
\label{eq:expansion}
  \varphi_K(g) = \sum_jc_j\Exp(\omega_j)
  = \sum_{i=0}^{k-1}\frac1{i!}\sum_jc_j\omega_j^i .
\end{equation}
Before we characterize the elements in the kernel of $\varphi_K$, we need the following technical lemma. 

\begin{lemma}
\label{lem:collinear}
  Let $n \geq 0$ and $r \geq 1$, let $u_1, \dots, u_r \in V$ be distinct with
  $r \leq n + 2$, and let $\eta_1, \dots, \eta_r \in \QQ^\times$ satisfy
  $\sum_j\eta_jh(u_j) = 0$ for every polynomial function $h$ on $V$ of
  degree at most $n$.  Then $r = n + 2$ and the points lie on an affine
  line.  If $a, x \in V$ with $x \neq 0$ and $b_1, \dots,
  b_r \in \QQ$ are such that $u_j = a + b_jx$ for all
  $j$, then $\sum_j\eta_j b_j^i = 0$ for $0 \leq i \leq n$, these equations
  determine $(\eta_1, \dots, \eta_r)$ up to a common factor, and
  $\sum_j\eta_j b_j^{n+1} \neq 0$.
\end{lemma}
\begin{proof}
  We first show $r = n + 2$. Suppose $r \leq n + 1$ and fix an index $i\in \{1, \dots, r\}$. Since the points are distinct, for every $j\neq i$, we can choose an affine-linear polynomial $f_j$ such that
  \[f_j(u_j) =0, \qquad f_j(u_i)\neq 0 \qquad (j \neq i). \] 
  Now define 
  \[h_i(u) = \prod_{j \neq i}f_j(u).\]
  It is a polynomial function on $V$ of degree at most $r-1\leq n$ with $h_i(u_i) \neq 0$ and $h_i(u_j) =0$ for $j\neq i$, so by the hypothesis
  \[ 0 = \sum_{j=1}^r \eta_j h_i(u_j) = \eta_i h_i(u_i) \neq 0.\]
  This is a contradiction, so $r = n + 2$. 

  Next, we show that $u_1,\dots,u_r$ must lie on an affine line. For $n = 0$ there are only two points, which always lie on a line. Now suppose the points do not lie on a line. After renumbering, we may assume that $u_1$, $u_2$, and $u_3$ are not collinear.
  Because $u_3$ does not lie on the line through $u_1$ and $u_2$, there is an affine-linear polynomial $f$ satisfying
  \[f(u_1) = f(u_2) =0,\qquad f(u_3)\neq 0.\]
  For every $j = 4,\dots,n + 2$ choose an affine-linear polynomial $g_j$ such that
  \[g_j(u_j) =0, \qquad g_j(u_3)\neq 0.\]
  Then $g(u) = f(u)\prod_{j=4}^{n+2}g_j(u)$ has degree at most $n$ and $g(u_1) = g(u_2) =0$, $g(u_j)=0$ for $j \geq 4$ and $g(u_3) \neq 0$. Using the hypothesis
  \[ 0 = \sum_{j = 1}^{n+2} \eta_j g(u_j) = \eta_3 g(u_3)\neq 0,\]
  we obtain a contradiction. 

  Now let $a, x \in V$ with $x \neq 0$ and $b_1, \dots, b_{n+2} \in \QQ$ be such that $u_j = a + b_jx$ for all $j$.  The $b_j$ are
  pairwise distinct because the $u_j$ are.  Choose a
  linear functional $\ell \colon V \to \QQ$ with $\ell(x) = 1$.  For
  $0 \leq i \leq n$ the function $h_i(u) \defas \ell(u - a)^i$ is a
  polynomial function on $V$ of degree $i$ with $h_i(u_j) = b_j^i$, so
  the hypothesis gives
  \[
    \sum_{j=1}^{n+2}\eta_jb_j^i = 0 \qquad (0 \leq i \leq n).
  \]
  These equations form the homogeneous linear system
  \[
    \begin{pmatrix}
      1 & 1 & \cdots & 1\\
      b_1 & b_2 & \cdots & b_{n+2}\\
      b_1^2 & b_2^2 & \cdots & b_{n+2}^2\\
      \vdots & \vdots & & \vdots\\
      b_1^n & b_2^n & \cdots & b_{n+2}^n
    \end{pmatrix}
    \begin{pmatrix}
      \eta_1\\ \eta_2\\ \vdots\\ \eta_{n+2}
    \end{pmatrix}
    = 0
  \]
  of $n + 1$ equations in $n + 2$ unknowns.  The first $n + 1$ columns of
  the coefficient matrix form the Vandermonde matrix of $b_1, \dots,
  b_{n+1}$, which is invertible because the $b_j$ are distinct.  So the
  coefficient matrix has rank $n + 1$, its kernel is one-dimensional, and
  the equations determine $(\eta_1, \dots, \eta_{n+2})$ up to a common
  factor.  If also $\sum_j\eta_jb_j^{n+1} = 0$, then $(\eta_1, \dots,
  \eta_{n+2})$ is in the kernel of the $(n+2)\times (n+2)$ Vandermonde matrix of $b_1, \dots, b_{n+2}$, which is invertible. This contradicts $\eta_j \in \QQ^\times$. 
\end{proof}
With the lemma, the kernel of $\varphi_K$ on short elements can be described.
\begin{proposition}
\label{prop:targetkernel}
  Let $g = \sum_{j=1}^rc_jm_j \in L$ be in reduced form with $r \leq k$,
  and group its terms by their logs.  Then $g \in \ker\varphi_K$ if and
  only if one of the following holds.
  \begin{enumerate}[label=(\roman*), ref=(\roman*)]
    \item\label{it:targetkernel_1} Every group has coefficient sum zero.
    \item\label{it:targetkernel_2} $r = k$, and there are $a, x \in V$ with $x
      \neq 0$ and distinct $\nu_1, \dots, \nu_k \in \QQ$ such that
      $\omega_j = a + \nu_jx$ for all $j$, the coefficients satisfy
      $\sum_jc_j\nu_j^i = 0$ for $0 \leq i \leq k - 2$, and $K_1(x) =
      \dots = K_M(x) = 0$.
  \end{enumerate}
\end{proposition}
\begin{proof}
  Let $\omega$ be the log of one group. Define
  \[\Lambda_\omega \defas \sum_{\substack{j=1\\ \omega = \omega_j}}^r c_j.\]
  By~\eqref{eq:expansion},
  \begin{align*}
    \varphi_K(g) &= \sum_{i=0}^{k-1}\frac1{i!}\sum_jc_j\omega_j^i\\
  &= \sum_{i=0}^{k-1} \frac{1}{i!} \sum_\omega \Lambda_\omega \omega^i.
  \end{align*}
  The $k$ inner sums are in distinct graded components, so $\varphi_K(g) =0$ if and only if all of them vanish. For $\gamma \in \ZZ_{\geq 0}^{N+1}$ write $v^\gamma \defas v_0^{\gamma_0}\cdots v_N^{\gamma_N}$, $|\gamma| \defas \gamma_0 + \dots + \gamma_N$ and, for $\omega = \sum_{l=0}^N \omega_l v_l \in V$, $\omega^\gamma \defas \omega_0^{\gamma_0}\cdots\omega_N^{\gamma_N} \in \QQ$. By the multinomial theorem,
  \[\omega^i = \left(\sum_{l=0}^N \omega_l v_l\right)^i = \sum_{\substack{\gamma\in \ZZ_{\geq 0}^{N+1}\\ |\gamma| = i}} \binom{i}{\gamma} \omega^\gamma v^\gamma,\]
  where $\binom{i}{\gamma} = \frac{i!}{\gamma_0!\cdots\gamma_N!}$. For $i \leq k-2$, the $v^\gamma$ with $|\gamma| = i$ form a basis of the component $\Sym^iV$ of $A_K$ and the multinomial coefficients are nonzero, so $\sum_\omega \Lambda_\omega \omega^i = 0$ if and only if $\sum_\omega \Lambda_\omega \omega^\gamma = 0$ for every $\gamma$ with $|\gamma| = i$. The maps $\omega \mapsto \omega^\gamma$ with $|\gamma| \leq k-2$ span the polynomial functions on $V$ of degree at most $k-2$. Hence the sums for $i \leq k-2$ all vanish if and only if $\sum_\omega \Lambda_\omega h(\omega) = 0$ for every polynomial function $h$ on $V$ of degree at most $k-2$.

  Now suppose $\varphi_K(g) = 0$, so that all $k$ sums vanish. If all $\Lambda_\omega$ vanish, we are in case~\ref{it:targetkernel_1}. Otherwise, the logs $\omega$ with $\Lambda_\omega\neq 0$ are at most $r \leq k$ distinct points of $V$, and we apply Lemma~\ref{lem:collinear} with $n = k-2$ to them, with the $\Lambda_\omega$ as the coefficients $\eta_j$. It shows that there are $k$ such logs, so $r = k$. Thus every group is a single term and $\Lambda_{\omega_j} = c_j$. Moreover, the logs lie on an affine line. We may write $\omega_j = a + \nu_j x$ with $a,x\in V$, $x\neq 0$, and $\nu_j\in \QQ$ distinct. By Lemma~\ref{lem:collinear}, $\sum_jc_j\nu_j^i = 0$ for $i
  \leq k - 2$ and $\sum_jc_j\nu_j^{k-1} \neq 0$.  For every
  $i \leq k - 1$, the binomial theorem gives
  \begin{align*}
    \sum_jc_j(a + \nu_jx)^i
    &= \sum_jc_j\sum_{t=0}^{i}\binom it\,\nu_j^t\,a^{\,i-t}x^t \\
    &= \sum_{t=0}^{i}\binom it\Bigl(\sum_jc_j\nu_j^t\Bigr)a^{\,i-t}x^t .
  \end{align*}
  For $i \leq k - 2$ every inner sum vanishes.  For $i = k - 1$ only the
  term $t = k - 1$ remains, with the nonzero coefficient
  $\sum_jc_j\nu_j^{k-1}$, so the last sum in~\eqref{eq:expansion}
  vanishes if and only if $x^{k-1} = 0$ in $A_K$, that is, by
  Lemma~\ref{lem:topdegree}, if and only if $K_1(x) = \cdots = K_M(x) = 0$.
  Thus we are in case~\ref{it:targetkernel_2}.

  Conversely, under~\ref{it:targetkernel_1} all $\Lambda_\omega$ vanish, so all $k$ sums vanish. Under~\ref{it:targetkernel_2} the $\nu_j$ are distinct, so every group is a single term with $\Lambda_{\omega_j} = c_j$. Now the computation above, together with $x^{k-1} = 0$ in $A_K$ by Lemma~\ref{lem:topdegree}, shows that all $k$ sums vanish.
\end{proof}
The proof of Theorem~\ref{thm:main} uses the proposition only through
the following consequences for the short elements of $J_0$.
\begin{corollary}
\label{cor:target}
  \begin{enumerate}
    \item[(i)] For $d \in \ZZ^N$ one has $\varphi_K(\sigma_d) =
      (-1)^{k-1}(d + v_0)^{k-1}$.  In particular, $\sigma_d \in
      \ker\varphi_K$ if and only if $K_1, \dots, K_M$ vanish at $d +
      v_0$.
    \item[(ii)] Suppose that no nonzero $x \in \QQ^N$ is a common zero of
      $K_1, \dots, K_M$.  Then no nonzero element of $\QQ[D_1^{\pm1},
      \dots, D_N^{\pm1}]$ with at most $k$ terms lies in $\ker\varphi_K$.
    \item[(iii)] $(D_1 - 1)^k \in \ker\varphi_K$.
  \end{enumerate}
\end{corollary}
\begin{proof}
  (i): Put $x = d + v_0$. The $j$th term of $\sigma_d$ is $\varepsilon_jX_j D^{jd}$. Its monomial has log $jd + jv_0 = jx$, so $\varphi_K(X_jD^{jd}) = \Exp(jx) = \Exp(x)^j$. Since $\varepsilon_j = (-1)^j\binom{k-1}{j}$, the binomial theorem gives
  \[
    \varphi_K(\sigma_d) = \sum_{j=0}^{k-1}(-1)^j\binom{k-1}{j}\Exp(x)^j
    = \bigl(1 - \Exp(x)\bigr)^{k-1} .
  \]
  Here $\Exp(x) - 1 = x + h$ with $h \in \nn^2$, and every term in the
  expansion of $(x + h)^{k-1}$ other than $x^{k-1}$ lies in $\nn^k = 0$, so $\varphi_K(\sigma_d) = (-1)^{k-1}x^{k-1}$. By Lemma~\ref{lem:topdegree}, this is zero if and only if $K_1, \dots, K_M$ vanish at $x = d + v_0$.

  (ii): Let $g = \sum_{j=1}^rc_jD^{d_j}$ be nonzero, in reduced form, with
  $r \leq k$, and suppose $g \in \ker\varphi_K$.  Every monomial $D^{d_j}$
  has log $d_j \in \QQ^N$, and the logs are pairwise
  distinct because the monomials are.  Hence every group in
  Proposition~\ref{prop:targetkernel} is a single term with nonzero coefficient
  sum, so Proposition~\ref{prop:targetkernel}\ref{it:targetkernel_1} does not
  hold and Proposition~\ref{prop:targetkernel}\ref{it:targetkernel_2} does.
  Then the logs are $d_j = a + \nu_jx$ with $a, x \in V$, $x \neq 0$, distinct $\nu_j \in \QQ$, and
  $K_1(x) = \dots = K_M(x) = 0$.  Here $d_2 - d_1 = (\nu_2 - \nu_1)x$ lies
  in $\QQ^N$ and $\nu_2 \neq \nu_1$, so $x \in \QQ^N$.  Thus $x$ is a
  nonzero common zero of $K_1, \dots, K_M$ in $\QQ^N$, contrary to the
  hypothesis.

  (iii): $\varphi_K(D_1 - 1) = \Exp(v_1) - 1 = \sum_{i=1}^{k-1}v_1^i/i!$ lies
  in $\nn$, since every summand has positive degree.  As $\varphi_K$ is a
  ring homomorphism, $\varphi_K\bigl((D_1 - 1)^k\bigr) = (\Exp(v_1) - 1)^k
  \in \nn^k = 0$.
\end{proof}

\section{Proof of Theorem~\ref{thm:main}}\label{sec:main}
It remains to compile $P$ into forms of degree $k - 1$ for the target
algebra and to assemble the ideal $I_P$.  We start from the quadratic
forms of~\cite{BoegeHoferKahle2026} and multiply each of them by the
$(k - 3)$rd powers of the coordinates.  We then define $I_P$ and deduce
Theorem~\ref{thm:main}.

In~\cite[Section~4]{BoegeHoferKahle2026} the equation $P = 0$ is compiled
into a system of equations of degree at most two with the same integral
solvability.  This system is homogenized, with homogenizing variable $t$
there and $z$ here, and two guards are added, quadrics without nontrivial
rational zeros on $z = 0$. 
\begin{lemma}[{\cite[Lemmas~4.1 and~4.2]{BoegeHoferKahle2026}}]
\label{lem:paper}
  There is an algorithm which computes from any $P \in \ZZ[y_1, \dots,
  y_n]$ an integer $N \geq 1$ and quadratic forms $Q_1, \dots, Q_{M'} \in
  \ZZ[d_1, \dots, d_N, z]$ such that the origin is the only rational
  common zero of $Q_1, \dots, Q_{M'}$ with $z = 0$, and some $d \in
  \ZZ^N$ satisfies $Q_j(d, 1) = 0$ for all $j$ if and only if $P$ has a
  zero in $\ZZ^n$.
\end{lemma}

Let $Q_1, \dots, Q_{M'}$ be the quadratic forms of Lemma~\ref{lem:paper}
computed from $P$.  The target algebra needs forms of degree $k - 1$.
For an integer $k \geq 3$ the \emph{compiled system} $K^{(k)}$ consists
of the $M'(N + 1)$ forms
\begin{equation}\label{eq:compiled}
  Q_jd_1^{k-3},\ \dots,\ Q_jd_N^{k-3},\ Q_jz^{k-3}
  \qquad (1 \leq j \leq M')
\end{equation}
of degree $k - 1$ on $V$, whose coefficients are those of the $Q_j$.
For $k = 3$ every factor is $1$.

\begin{proposition}
\label{prop:compilers}
  Let $k \geq 3$.  A vector $x \in V$ is a common zero of $K^{(k)}$ if
  and only if it is a common zero of $Q_1, \dots, Q_{M'}$.  In
  particular, the only common zero of $K^{(k)}$ in $\QQ^N$ is $0$, and $K^{(k)}$ vanishes at $d + v_0$ for some $d \in \ZZ^N$ if and only if $P$ has a zero in $\ZZ^n$.
\end{proposition}
\begin{proof}
  Every form of $K^{(k)}$ is a multiple of some $Q_j$, so a common zero
  of $Q_1, \dots, Q_{M'}$ is a common zero of $K^{(k)}$.  Conversely,
  let $x$ be a common zero of $K^{(k)}$.  If $x = 0$, then $Q_j(x) = 0$
  for all $j$ because the $Q_j$ are forms.  Otherwise some coordinate
  $u \in \{d_1, \dots, d_N, z\}$ has $u(x) \neq 0$, and
  $Q_j(x)u(x)^{k-3} = 0$ gives $Q_j(x) = 0$ for all $j$.  The vectors of
  $\QQ^N$ are the vectors of $V$ with $z = 0$, and $d + v_0$ is the
  point $(d, 1)$, so the two further claims follow from
  Lemma~\ref{lem:paper}.
\end{proof}
Fix $k \in \{4, 5\}$ and let $N$ and $K \defas K^{(k)}$ be computed from
$P$ as above. Let $A_K$ and $\varphi_K$ be the target algebra and the
homomorphism of Section~\ref{sec:target} for this system.  Put
\[
  J_P \defas J_0 \cap \ker\varphi_K \subseteq L, \qquad
  I_P \defas J_P \cap R ,
\]
and let $\mm_0 \defas (X_1 - 1, \dots, X_{k-1} - 1, D_1 - 1,
\dots, D_N - 1)$, a maximal ideal of $R$.
For $d \in \ZZ^N$ let $d^- \in \NN^N$ have the entries
$d_i^- \defas \max(0, -d_i)$.  The \emph{clearing} $\tilde\sigma_d \defas
D^{(k-1)d^-}\sigma_d$ is the least monomial multiple of $\sigma_d$ that
is a polynomial.

\begin{proposition}\label{prop:IP}
  Let $k \in \{4, 5\}$ and $P \in \ZZ[y_1, \dots, y_n]$.  The ideal $I_P$
  defined above has the following properties.
  \begin{enumerate}
    \item[(i)] $I_P$ is generated by at most $\binom{N+k+e_k-1}{e_k}$
      polynomials of total degree at most $e_k$, computable from $P$,
      and is primary to $\mm_0$.
    \item[(ii)] $I_P$ contains no nonzero polynomial with fewer than
      $k$ terms.
    \item[(iii)] Every polynomial in $I_P$ with exactly $k$ terms is a
      term times a clearing $\tilde\sigma_d$, and some $\tilde\sigma_d$
      with $d \in \ZZ^N$ lies in $I_P$ if and only if $P$ has a zero
      in $\ZZ^n$.
    \item[(iv)] $I_P$ contains $(D_1 - 1)^k$, which has $k + 1$ terms.
  \end{enumerate}
\end{proposition}

\begin{proof}
(i): Let
  \[
    \psi\colon R \to A_0 \times A_K, \quad
    \psi(f) \defas (\Phi(f), \varphi_K(f)),
  \]
  so that $\ker\psi = I_P$.  The affine coordinates
  \[
    u_j \defas X_j - 1 \quad (1 \leq j \leq k - 1), \qquad
    w_i \defas D_i - 1 \quad (1 \leq i \leq N)
  \]
  generate $\mm_0$, and their images under $\psi$ are
  $(x_j - 1, \Exp(jv_0) - 1)$ and $(C_i, \Exp(v_i) - 1)$.  Let $\bar\mm$
  be the image of $\mm$ in $A_0$.  Then $x_j - 1 = B_j \in \bar\mm$ for
  $j \leq k - 2$, $x_{k-1} - 1 = -\varepsilon_{k-1}^{-1}\sum_{j=1}^{k-2}
  \varepsilon_jB_j \in \bar\mm$ by~\eqref{eq:moments}, and
  $C_i \in \bar\mm$.  Moreover, $\Exp(v) - 1 = \sum_{i=1}^{k-1}v^i/i!$
  lies in $\nn$.  Hence $\psi(\mm_0) \subseteq \bar\mm \times \nn$, and
  since $\bar\mm^{e_k} = 0$ and $\nn^k = 0$, we have
  $\mm_0^{e_k} \subseteq \ker\psi = I_P$.

  Let $\Pi$ be the span of the monomials of degree at most $e_k - 1$ in
  $u_1, \dots, u_{k-1}, w_1, \dots, w_N$, which is the space of
  polynomials of total degree at most $e_k - 1$ in $R$.  Then
  $R = \Pi \oplus \mm_0^{e_k}$, and since $\mm_0^{e_k} \subseteq I_P$,
  \[
    I_P = \mm_0^{e_k} + \ker(\psi|_\Pi).
  \]
  On $\Pi$ we use the monomial basis, on $A_0$ the basis of
  Lemma~\ref{lem:reduction}, and on $A_K$ the monomials in
  $v_0, \dots, v_N$ of degree $i \leq k - 2$ together with a basis of
  $\Sym^{k-1}V/N_K$.  The matrix of $\psi|_\Pi$ in these bases is
  computable from the coefficients of $K$.  Gaussian elimination
  over~$\QQ$ then gives a basis of $\ker(\psi|_\Pi)$.
  Together with the monomials of degree $e_k$ in the $u_j, w_i$, which
  generate $\mm_0^{e_k}$, this gives at most
\[
\binom{N+k+e_k-2}{e_k-1} + \binom{N+k+e_k-2}{e_k} =
  \binom{N+k+e_k-1}{e_k}
\] generators of total degree at most $e_k$.
  Since $\psi(1) \neq 0$, the ideal $I_P$ is proper, and its radical is
  $\mm_0$, so it is $\mm_0$-primary
  by~\cite[Proposition~4.2]{AtiyahMacdonald}.

  (ii): Let $g\in J_P$ be nonzero with at most $k$ terms. By Theorem~\ref{thm:base}, $g$ is either a unit times an element of type~(a) or a unit times $\sigma_d$ for some $d\in \ZZ^N$. If $g = uh$ with a unit $u \in L$ and $h$ of type~(a), then $h =
u^{-1}g \in J_P \subseteq \ker\varphi_K$, but $h$ is a nonzero element
of $\QQ[D_1^{\pm1}, \dots, D_N^{\pm1}]$ with at most $k$ terms, which
contradicts Corollary~\ref{cor:target}(ii), because $K$ has no nonzero common zero in $\QQ^N$ by Proposition~\ref{prop:compilers}.  Hence $g = u\sigma_d$ for a unit $u \in L$ and some $d
\in \ZZ^N$.  Multiplication by a unit does not change the number of
terms. Hence, $g$ has exactly $k$ terms.  Thus $J_P$, and
with it $I_P \subseteq J_P$, contains no nonzero element with fewer
than $k$ terms, which is~(ii).

  (iii): Let $g\in I_P$ have exactly $k$ terms. By the proof of~(ii), $g = cX^aD^{d'} \sigma_d$ with $c\in \QQ^\times$, $a\in \ZZ^{k-1}$, and $d,d'\in\ZZ^N$. The exponent vectors of the $k$ terms are nonnegative, that is, $a\geq 0$ and $d' + jd \geq 0$ componentwise for $0\leq j \leq k-1$.   For a coordinate $i$ with $d_i \geq 0$ the case $j = 0$ gives $d'_i \geq 0$,
  and for $d_i < 0$ the case $j = k-1$ gives $d'_i \geq -(k-1)d_i$.  Together,
  $d' \geq (k-1)d^-$ componentwise.  Since $\tilde\sigma_d = D^{(k-1)d^-}\sigma_d$,
  \[
    g = c\,X^aD^{d' - (k-1)d^-}\,\tilde\sigma_d
  \]
  is a term times a clearing. Since $\sigma_d \in J_0$ by Lemma~\ref{lem:sigma_d_in_J0} and
$D^{(k-1)d^-}$ is a unit of $L$, the clearing $\tilde\sigma_d \in R$
lies in $I_P = J_P \cap R$ if and only if $\sigma_d \in \ker\varphi_K$,
that is, by Corollary~\ref{cor:target}(i), if and only if $K$ vanishes
at $d + v_0$. By Proposition~\ref{prop:compilers}, such a $d\in \ZZ^N$ exists if and only if $P$ has an integral zero. 

  (iv): $\Phi((D_1 - 1)^k) = C_1^k =0$, and $(D_1 - 1)^k \in \ker \varphi_K$ by Corollary~\ref{cor:target}(iii). Thus $(D_1 - 1)^k\in \ker \psi = I_P$.  By the binomial theorem, this polynomial has $k+1$ terms.
\end{proof}
Theorem~\ref{thm:main} follows by assembling the four parts.
\begin{proof}[Proof of Theorem~\ref{thm:main}]
  Given $P$, Lemma~\ref{lem:paper} computes $N$ and the quadratic forms
  $Q_j$, from these the system $K^{(k)}$ is written down, and
  Proposition~\ref{prop:IP}(i) computes generators of
  $I_P \subseteq R = \QQ[X_1, \dots, X_{k-1}, D_1, \dots, D_N]$ of total
  degree at most $e_k$.  This is the algorithm.  The ideal $I_P$ is
  zero-dimensional because it is $\mm_0$-primary.  By~(ii) and~(iv),
  $\tinv(I_P) \in \{k, k + 1\}$.  If
  some clearing $\tilde\sigma_d$ lies in $I_P$, then $\tinv(I_P) = k$.
  Conversely, if $g \in I_P$ has exactly $k$ terms, then
  $g = u\tilde\sigma_d$ with a term $u$ by~(iii), and $u$ is a unit of
  $L$, so $\tilde\sigma_d = u^{-1}g \in J_P \cap R = I_P$.  Hence
  $\tinv(I_P) = k$ if and only if some $\tilde\sigma_d$ lies in $I_P$,
  that is, by~(iii), if and only if $P$ has an integral zero.
\end{proof}

\begin{remark}\label{rem:k3}
  For $k = 3$ the construction is the one
  of~\cite{BoegeHoferKahle2026} in other coordinates.  The recorder is
  $\sigma_d = 1 - 2X_1D^d + X_2D^{2d}$, the units are $x_1 = 1 + B_1$
  and $x_2 = 1 + 2B_1$, the base algebra is
  $\QQ[B_1, C_1, \dots, C_N]/(B_1^{e_3}, B_1C_i, C_iC_l)$, and the forms
  are the quadratic forms of Lemma~\ref{lem:paper} themselves.
  Let $S$, $T$ be the variables and $\tau_d = 1 - SD^d - TD^{-d}$ the
  trinomials of~\cite{BoegeHoferKahle2026}.  The isomorphism of Laurent
  rings $X_1 \mapsto (2T)^{-1}$, $X_2 \mapsto ST^{-1}$, $D_i \mapsto
  D_i$ sends $\sigma_d$ to $-T^{-1}D^d\tau_d$.  With $B_1 = B/(1 - B)$,
  for $B$ the coordinate of the base algebra there, it carries $\Phi$
  and $\varphi_K$ to the two homomorphisms
  of~\cite{BoegeHoferKahle2026}, whose base algebra is truncated at
  $B^5$.  Hence $e_3 = 5$ suffices, and Theorem~\ref{thm:base} for
  $k = 3$ is \cite[Proposition~2.4]{BoegeHoferKahle2026}.  The
  isomorphism maps $J_P$ onto the ideal $J_P$
  of~\cite{BoegeHoferKahle2026}.  It does not map
  $\QQ[X_1, X_2, D_1, \dots, D_N]$ into $\QQ[S, T, D_1, \dots, D_N]$,
  since $X_1 \mapsto (2T)^{-1}$, so it does not identify the two
  contractions $I_P$.
\end{remark}

\section{Variants of the main theorem}\label{sec:consequences}
\subsection*{Sharper forms of undecidability}
The proof of Proposition~\ref{prop:IP} gives more than Theorem~\ref{thm:main}
states, and as in~\cite[Corollary~4.6]{BoegeHoferKahle2026} this
yields sharper forms of undecidability.

\begin{corollary}\label{cor:variants}
  Let $k \in \{3, 4, 5\}$.  The following decision problems about ideals
  $I \subseteq \QQ[x_1, \dots, x_m]$, presented by finite lists of
  generators, are many-one equivalent to the halting problem:
  \begin{enumerate}
    \item[(A)] whether $I$ contains a polynomial with exactly $k$ terms;
    \item[(B)] whether $I$ contains a nonzero polynomial with at most
      $k$ terms;
    \item[(C)] under the promise that $\tinv(I) \in \{k, k + 1\}$,
      whether $\tinv(I) = k$.
  \end{enumerate}
  The equivalence persists if the ideals are restricted to be
  zero-dimensional.  Without this restriction, problem~(B) is many-one
  equivalent to the halting problem for every integer $k \geq 3$.
\end{corollary}
\begin{proof}
  For $k = 3$ the first statement
  is~\cite[Corollary~4.6]{BoegeHoferKahle2026}.  For $k \in \{4, 5\}$
  the proof given there applies with Proposition~\ref{prop:IP} in place
  of Theorem~4.5 there: the three problems are computably enumerable,
  and the zero-dimensional ideal $I_P$ contains no nonzero polynomial
  with fewer than $k$ terms, contains $(D_1 - 1)^k$, and contains a
  polynomial with exactly $k$ terms if and only if $P$ has an integral
  zero.

  Let $k \geq 3$.  Problem~(B) is computably enumerable by the same
  argument.  Conversely, the proof of Theorem~\ref{thm:fixed_k} computes
  from $P$ an ideal $I_P \cdot J_m$ with $\tinv(I_P \cdot J_m) \leq k$
  if and only if $P$ has an integral zero.  This is a many-one reduction
  from Hilbert's tenth problem, to which the halting problem is many-one
  reducible.
\end{proof}

\subsection*{One polynomial ring}
In Theorem~\ref{thm:fixed_k} the polynomial ring varies with the
input, because the integer $N$ of Lemma~\ref{lem:paper} depends on
$P$.  A universal Diophantine equation removes this dependence, as
in~\cite[Section~5]{BoegeHoferKahle2026}.

\begin{corollary}\label{cor:fixed_k_ring}
  Let $k \geq 3$ be an integer.  There are integers $s \geq 1$ and
  $\delta \geq 1$ such that no algorithm decides, for ideals
  $I \subseteq \QQ[x_1, \dots, x_s]$ presented by generators of total
  degree at most $\delta$, whether $\tinv(I) \leq k$.
\end{corollary}
\begin{proof}
  Let $U \in \ZZ[E, Y_1, \dots, Y_r]$ be the universal polynomial
  of~\cite[Section~5]{BoegeHoferKahle2026}, so that the $e$th Turing
  machine halts on the empty input if and only if
  $P_e \defas U(e, Y_1, \dots, Y_r)$ has an integral zero.  Choose
  $k_0 \in \{3, 4, 5\}$ and $m \geq 1$ with $k_0m \leq k < (k_0 + 1)m$
  as in the proof of Theorem~\ref{thm:fixed_k}.  By the proof
  of~\cite[Corollary~5.1]{BoegeHoferKahle2026}, the ideals $I_{P_e}$ of
  Theorem~\ref{thm:main} for $k_0 \in \{4, 5\}$, and
  of~\cite[Theorem~4.5]{BoegeHoferKahle2026} for $k_0 = 3$, lie in one
  polynomial ring in $N + k_0 - 1$ variables, with an integer $N$ that
  does not depend on $e$, and are generated in total degree at most
  $e_{k_0}$, where $e_3 \defas 5$.  Let $y$ be a new variable.  The
  ideals $H_e \defas I_{P_e} \cdot ((y - 1)^{m-1})$ lie in one
  polynomial ring in $s \defas N + k_0$ variables and are generated in
  total degree at most $\delta \defas e_{k_0} + m - 1$.  By
  Lemmas~\ref{lem:disjoint_mult} and~\ref{lem:Jm},
  $\tinv(H_e) = m\,\tinv(I_{P_e})$, and this is at most $k$ if and only
  if $\tinv(I_{P_e}) = k_0$, that is, if and only if the $e$th machine
  halts.  An algorithm as in the statement would therefore decide the
  halting problem.
\end{proof}

\section{Hilbert's tenth problem over $\QQ$}\label{sec:h10q}
Hilbert's tenth problem over $\QQ$ asks whether a polynomial
$P \in \ZZ[y_1, \dots, y_n]$ has a zero in $\QQ^n$.  Its
undecidability was announced in
2026~\cite{OpenAI2026, BhargavaBurungale2026}, and neither work is
refereed or formalized at the time of writing.  The reduction of
Section~\ref{sec:main} starts from Hilbert's tenth problem over $\ZZ$.
By Theorem~\ref{thm:h10q}, the target algebra alone, without the base
ideal, yields a reduction from the problem over $\QQ$, for every
$k \geq 3$ and with ideals generated in total degree at most $k$.  By
Corollary~\ref{cor:h10q}, if Hilbert's tenth problem over $\QQ$ is
undecidable, so is our problem for such ideals.

Let $k \geq 3$ and $N \geq 1$ be integers, let $V$ be the
$\QQ$-vector space of Section~\ref{sec:setting} with basis
$v_0, v_1, \dots, v_N$, let $K_1, \dots, K_M$ be forms of degree
$k - 1$ on $V$, and let $A_K$ be the target algebra of
Section~\ref{sec:target}.  Section~\ref{sec:setting} fixes
$k \in \{4, 5\}$, but the proofs of Section~\ref{sec:target} do not
use this restriction, and we use its results for every $k \geq 3$.
Let $R' \defas \QQ[D_0, D_1, \dots, D_N]$,
and define the homomorphism
\[
\psi_K\colon R' \to A_K, \quad D_i \mapsto \Exp(v_i) \quad (0 \leq i \leq N).
\]
For $\alpha \in \NN^{N+1}$ we write
$D^\alpha \defas D_0^{\alpha_0}D_1^{\alpha_1}\cdots D_N^{\alpha_N}$ and
identify $\alpha$ with the vector $\sum_{i=0}^N\alpha_iv_i \in V$,
whose $z$-coordinate is $\alpha_0$.  Since
$\Exp(v + v') = \Exp(v)\Exp(v')$, for $\alpha_j \in \NN^{N+1}$
\[
  \psi_K\Bigl(\sum_jc_jD^{\alpha_j}\Bigr) = \sum_jc_j\Exp(\alpha_j),
\]
which is the expansion~\eqref{eq:expansion} with the exponent vectors
$\alpha_j$ as logs.  The proof
of Proposition~\ref{prop:targetkernel} uses only this expansion, so
the proposition holds for $\psi_K$.  Put
\[
  I_K \defas \ker\psi_K, \qquad
  \mm' \defas (D_0 - 1, D_1 - 1, \dots, D_N - 1) \subseteq R' .
\]

\begin{proposition}\label{prop:fatpoint}
  Let $K_1, \dots, K_M$ be forms of degree $k - 1$ on $V$.  The ideal
  $I_K$ defined above has the following properties.
  \begin{enumerate}
    \item[(i)] $\mm'^k \subseteq I_K$, the ideal $I_K$ is
      $\mm'$-primary, and generators of $I_K$ of total degree at most
      $k$ are computable from $K_1, \dots, K_M$.
    \item[(ii)] $I_K$ contains no nonzero polynomial with fewer than $k$
      terms, and it contains a polynomial with exactly $k$ terms if and
      only if $K_1, \dots, K_M$ have a common zero in $V \setminus \{0\}$.
    \item[(iii)] $I_K$ contains $(D_1 - 1)^k$, which has $k + 1$ terms.
  \end{enumerate}
  In particular, $\tinv(I_K) \in \{k, k + 1\}$, and $\tinv(I_K) = k$ if
  and only if $K_1, \dots, K_M$ have a common zero in $V \setminus \{0\}$.
\end{proposition}
\begin{proof}
  (i): The images $\psi_K(D_i - 1) = \Exp(v_i) - 1$ lie in $\nn$, so
  $\psi_K(\mm'^k) \subseteq \nn^k = 0$.  Since $\psi_K(1) = 1$, the
  ideal $I_K$ is proper, and with $\mm'^k \subseteq I_K$ its radical is
  $\mm'$, so $I_K$ is
  $\mm'$-primary~\cite[Proposition~4.2]{AtiyahMacdonald}.  Modulo
  $\mm'^k$ every polynomial is congruent to one of degree less than $k$
  in the coordinates $D_0 - 1, \dots, D_N - 1$, so $I_K$ is generated
  by the monomials of degree $k$ in these coordinates together with a
  basis of the kernel of $\psi_K$ on the polynomials of degree less
  than $k$ in them, which Gaussian elimination computes as in the proof
  of Proposition~\ref{prop:IP}(i).

  (ii): Let $g = \sum_{j=1}^rc_jD^{\alpha_j} \in I_K$ be nonzero with
  $r \leq k$ terms, that is, with nonzero $c_j \in \QQ$ and pairwise
  distinct $\alpha_j \in \NN^{N+1}$.  Its logs $\alpha_j$ are pairwise
  distinct and its coefficients $c_j$ are nonzero, so every group in
  Proposition~\ref{prop:targetkernel} is a single term.  Hence
  Proposition~\ref{prop:targetkernel}\ref{it:targetkernel_1} does not
  hold, and Proposition~\ref{prop:targetkernel}\ref{it:targetkernel_2}
  gives $r = k$ and a common zero
  $x \in V \setminus \{0\}$ of $K_1, \dots, K_M$.  Conversely, let
  $x \in V \setminus \{0\}$ be a common zero.  The forms are
  homogeneous and the coordinates of $x$ are rational, so after
  multiplying $x$ by a common denominator of its coordinates we may
  assume $x \in \ZZ^{N+1}$.  Let $b \in \NN^{N+1}$ be such that
  $b + jx \in \NN^{N+1}$ for $0 \leq j \leq k - 1$, and put
  \[
    g \defas \sum_{j=0}^{k-1}(-1)^{k-1-j}\binom{k-1}{j}D^{b+jx} \in R' .
  \]
    Since $x \neq 0$, the exponents $b + jx$ are pairwise distinct, so
  $g$ has exactly $k$ terms.  Since $\Exp$ is multiplicative, the
  binomial theorem gives
  $\psi_K(g) = \Exp(b)\bigl(\Exp(x) - 1\bigr)^{k-1}$.  Here
  $\Exp(x) - 1 = x + h$ with $h \in \nn^2$, and every term of
  $(x + h)^{k-1}$ other than $x^{k-1}$ lies in $\nn^k = 0$, so
  $\psi_K(g) = \Exp(b)\,x^{k-1}$.  Since $\Exp(b)$ is a unit,
  $\psi_K(g) = 0$ if and only if $x^{k-1} = 0$, that is, by
  Lemma~\ref{lem:topdegree}, if and only if $K_1, \dots, K_M$ vanish
  at $x$.  Hence $g \in I_K$.

  (iii): $(D_1 - 1)^k \in \mm'^k \subseteq I_K$ by~(i), and it has
  $k + 1$ terms by the binomial theorem.
\end{proof}

The compiler of Lemma~\ref{lem:paper} works over $\QQ$ as well.

\begin{lemma}\label{lem:paperQ}
  For the forms $Q_1, \dots, Q_{M'}$ of Lemma~\ref{lem:paper} computed
  from $P$, some $d \in \QQ^N$ satisfies $Q_j(d, 1) = 0$ for all $j$ if
  and only if $P$ has a zero in $\QQ^n$.
\end{lemma}
\begin{proof}
  The system of~\cite[Lemma~4.1]{BoegeHoferKahle2026} is a
  straight-line program for $P$ in which each auxiliary variable equals
  a polynomial in the preceding ones and the last one is set to zero,
  so its solutions over $\QQ$ correspond to the zeros of $P$ in $\QQ^n$,
  as over $\ZZ$.  Let
  $w_1, \dots, w_r$ be the variables of the system and
  $h, h', u_1, \dots, u_4$ the six further coordinates
  of~\cite[Lemma~4.2]{BoegeHoferKahle2026}.  Its two guards are
  \[
    h^2 - 3h'^2 - z^2 \qquad\text{and}\qquad
    \sum_{i=1}^rw_i^2 + u_1^2 + \dots + u_4^2 - hz .
  \]
  A rational solution $w$ of the system extends to a common zero with
  $z = 1$: choose an integral solution of
  $h^2 - 3h'^2 = 1$ with $h \geq \sum_iw_i^2$, write
  $h - \sum_iw_i^2 = p/q$ with integers $p \geq 0$ and $q \geq 1$, write
  $pq = a_1^2 + \dots + a_4^2$ with $a_l \in \ZZ$ by Lagrange's
  four-square theorem, and put $u_l \defas a_l/q$.  Then
  $\sum_lu_l^2 = p/q$, so both guards vanish.  Conversely, a common
  zero with $z = 1$ restricts to a rational solution of the system.
\end{proof}

\begin{theorem}\label{thm:h10q}
  Let $k \geq 3$.  There is an algorithm which computes from a
  polynomial $P \in \ZZ[y_1, \dots, y_n]$ an integer $N \geq 1$ and
  generators of total degree at most $k$ of an $\mm'$-primary ideal
  $I_P' \subseteq \QQ[D_0, D_1, \dots, D_N]$ such that $\tinv(I_P') = k$
  if $P$ has a zero in $\QQ^n$ and $\tinv(I_P') = k + 1$ otherwise.
\end{theorem}
\begin{proof}
  Let $N$ and $Q_1, \dots, Q_{M'}$ be computed from $P$ by
  Lemma~\ref{lem:paper}, and let $K \defas K^{(k)}$ be the compiled
  system~\eqref{eq:compiled}.  By
  Proposition~\ref{prop:compilers}, a common zero $x \neq 0$ of $K$ is a
  common zero of the $Q_j$.  Hence $x$ has $z \neq 0$ by
  Lemma~\ref{lem:paper}, and $x/z$ is a common zero with $z = 1$ because
  the $Q_j$ are homogeneous.  By Lemma~\ref{lem:paperQ}, $P$ then has a
  rational zero.  Conversely, a common zero $(d, 1)$ of the $Q_j$ with
  $d \in \QQ^N$ is a nonzero common zero of $K$.  Put
  $I_P' \defas I_K$ and apply Proposition~\ref{prop:fatpoint} to the
  system $K$.
\end{proof}

\begin{corollary}\label{cor:h10q}
  Let $k\geq 3$. If Hilbert's tenth problem over $\QQ$ is undecidable, there is no algorithm that, given finitely many
  generators of an ideal $I \subseteq \QQ[x_1, \dots, x_m]$, decides
  whether $\tinv(I) \leq k$.  This remains true for zero-dimensional
  ideals generated in total degree at most $k$, under the promise that
  $\tinv(I) \in \{k, k + 1\}$.
\end{corollary}
\begin{proof}
  The restricted problem is a special case of the unrestricted one, so
  it suffices to treat the restricted problem.  By
  Theorem~\ref{thm:h10q} the ideal $I_P'$ is generated in total degree
  at most $k$ and has $\tinv(I_P') \in \{k, k + 1\}$, and it is
  zero-dimensional because it is $\mm'$-primary.  So $P \mapsto I_P'$ is
  a many-one reduction from Hilbert's tenth problem over $\QQ$ to the
  restricted problem, and an algorithm for the restricted problem would
  decide whether $P$ has a zero in $\QQ^n$.
\end{proof}

Theorem~\ref{thm:h10q} explains the role of the base ideal in
Theorem~\ref{thm:main}.  By Proposition~\ref{prop:targetkernel}, a
polynomial with $k$ terms in $\ker\varphi_K$ whose logs are pairwise
distinct has logs on an affine line whose direction is a common zero
of the forms.  In $I_K$, where there is no base ideal, every direction
occurs.  For $x = d + zv_0 \neq 0$ with $d \in \ZZ^N$ and $z \in \ZZ$,
the polynomial $g$ constructed from $x$ in the proof of
Proposition~\ref{prop:fatpoint}(ii) has $k$ terms with exponents on a
line of direction $x$, and $g \in I_K$ if and only if the forms vanish
at $x$.  If $z \neq 0$, then, since the forms are homogeneous, they
vanish at $x$ if and only if they vanish at $x/z = d/z + v_0$.  So the
forms test the rational point $d/z \in \QQ^N$, and every point of
$\QQ^N$ is of this form.  By Theorem~\ref{thm:base}, the base ideal
admits only directions in $\QQ^N$, which the guards of
Lemma~\ref{lem:paper} exclude, and the directions $d + v_0$ of the
recorders $\sigma_d$, through which the forms test the integer point
$d$.

\section*{Acknowledgments}
The author is supported by the Deutsche Forschungsgemeinschaft (DFG, German
Research Foundation) within SPP 2458 ``Combinatorial Synergies'' -- 539866293. 
\printbibliography
\enlargethispage{3\baselineskip}
\end{document}